\documentclass[11pt]{amsart}
\usepackage[utf8]{inputenc}
\usepackage{tabularx}
\usepackage{supertabular}
\usepackage{mathrsfs}
\usepackage{mathtools}
\usepackage{tikz-cd}
\usepackage[all]{xy}
\usepackage{hyperref, amsmath, amssymb, amsthm, thmtools, fullpage, environ, enumitem}
\usepackage[capitalise, nameinlink]{cleveref}
\usepackage[backend=bibtex, style=alphabetic, citestyle=alphabetic]{biblatex}

\def\N{{\mathbb{N}}}
\def\C{{\mathbb{C}}}

\def\H{{\mathcal{H}}}

\renewcommand{\k}{\mathcal{K}}

\DeclareMathOperator{\Ad}{\mathrm{Ad}}

\newtheorem{theorem}{Theorem}[section]
\newtheorem{prop}[theorem]{Proposition}
\newtheorem{cor}[theorem]{Corollary}
\newtheorem{lemma}[theorem]{Lemma}

\theoremstyle{definition}
\newtheorem{definition}[theorem]{Definition}

\newtheorem{rem}[theorem]{Remark}
\newtheorem{example}[theorem]{Example}

\hypersetup{
colorlinks,
linkcolor=blue,          
filecolor=magenta,      
urlcolor=cyan           
}

\title{Coactions of groups on product systems}
\author{Sureshkumar Mariappan and Jitender Sharma}
\email{sureshkumarm@imsc.res.in, jitendermath1729@gmail.com}

\begin{document}

\maketitle

\begin{abstract}
Let $X$ be a product system over a semigroup $P$ with coefficient algebra $A$ with faithful and essential fibres, and let $G$ be a locally compact group. We introduce coactions of $G$ on $X$ and show that the crossed products of the fibres form a product system $X\rtimes_\sigma G$ over $P$ with coefficient algebra $A\rtimes G$. When $G$ is abelian, this agrees with the crossed product of $X$ by the corresponding action of the dual group studied by Deaconu and Huang. We show that, under a natural invariance condition, a coaction on $X$ induces a coaction $\gamma$ on the Cuntz--Pimsner algebra $\mathcal{O}_X$ and a surjection $\mathcal{O}_{X\rtimes_\sigma G}\to\mathcal{O}_X\rtimes_\gamma G$, which is an isomorphism under a mild condition. 
\end{abstract}
\section{Introduction}
Let $(X,A)$ be a $C^*$-correspondence, Pimsner \cite{pimsner} constructed a $C^{\ast}$-algebra $\mathcal{O}_X$ which contains, as special cases, the Cuntz--Krieger algebras and the crossed products by $\mathbb{Z}$. The construction of Pimsner required the left action of $A$ on $X$ to be injective, Katsura \cite{katsura} removed this condition and introduce these algebras for general correspondence. The algebra $\mathcal{O}_X$ is now called the Cuntz--Pimsner algebra of $(X,A)$, and many of its properties can be studied from the correspondence itself.

This applies in particular to symmetries. If a locally compact group $G$ acts on $(X,A)$, then by the universal property of $\mathcal{O}_X$, $G$ acts on $\mathcal{O}_X$, and there are two natural algebras to compare. The crossed product $\mathcal{O}_X\rtimes G$ and the Cuntz--Pimsner algebra of the crossed product correspondence $X\rtimes G$. Hao and Ng \cite{hao_ng_iso} proved that they are isomorphic when $G$ is amenable:
\[
\mathcal{O}_{X\rtimes G}\cong\mathcal{O}_X\rtimes G.
\]
The Hao--Ng isomorphism problem asks whether the above isomorphism remains valid, for either the full or the reduced crossed product, if one moves beyond the class of amenable groups.

There is a dual version of this picture, in which actions are replaced by coactions. Kaliszewski, Quigg and Robertson \cite{coaction_quigg} showed that, under a mild invariance condition, a coaction of $G$ on $(X,A)$ induces a coaction of $G$ on $\mathcal O_X$. They also showed that $\mathcal O_{X\rtimes G}\cong\mathcal O_X\rtimes G$ whenever the canonical maps of $(X,A)$ into the crossed product are Cuntz--Pimsner covariant. This is the case, in particular, if $G$ is amenable or if the left action of $A$ on $X$ is injective. Kim \cite{kim_coactions} extended these results to coactions of Hopf $C^*$-algebras. For abelian $G$, coactions of $G$ correspond to actions of the dual group $\widehat G$, so in this case the two versions of the Hao--Ng isomorphism are related by duality.

The purpose of this paper is to establish the Hao--Ng isomorphism for coactions on product systems. Product systems of Hilbert spaces over semigroups were studied by Dinh \cite{Dinh_Prodsystem}, Fowler \cite{Fowler_Prodsys_compact}, and Fowler--Raeburn \cite{fowler_raeburn_prodsys}, as discrete analogues of Arveson's continuous product systems \cite{Arveson}. Inspired by these works, Fowler \cite{fowler_product_systems} introduced discrete product systems of $C^*$-correspondences over a countable semigroup $P$, together with their Toeplitz and Cuntz--Pimsner algebras. This framework simultaneously generalizes Pimsner's construction for a single correspondence (the case $P=\mathbb N$) and covers many important classes of $C^*$-algebras: the $C^*$-algebras of higher-rank graphs arise from product systems over $\mathbb N^k$, and product systems also encode semigroup dynamical systems.

Symmetries of product systems are therefore a natural object of study. Deaconu and Huang \cite{deaconu_huang} considered group actions on product systems, showed that the fibrewise crossed products again form a product system, and established Hao--Ng isomorphism for row-finite, faithful product systems over $\mathbb N^k$ and amenable groups. Coactions are equally natural here: for instance, a labelling of a higher-rank graph by a group $G$ gives rise to a coaction of $G$ on the associated product system. In this paper we develop the theory of coactions on product systems and prove the corresponding Hao--Ng isomorphism.

Our main results are as follows. Let $X$ be a product system over a countable semigroup $P$ with essential and faithful fibres, and let $G$ be a locally compact group. We introduce coactions of $G$ on $X$ (\autoref{def_coaction_product}) and show that the fibrewise crossed products form a product system $X\rtimes_\sigma G$ with coefficient algebra $A\rtimes_\delta G$  (\autoref{thm_crossedproduct_product_system}). When $G$ is abelian, $X\rtimes_\sigma G$ agrees with the crossed product of Deaconu and Huang by the dual action (\cite[Theorem 3.5]{deaconu_huang} and \autoref{thm_crossed_product_abelian_ps}). Under a natural invariance condition, the coaction induces a coaction $\gamma$ on $\mathcal O_X$ (\autoref{thm_coaction_X}), and we obtain the Hao--Ng isomorphism
\[
\mathcal O_{X\rtimes_\sigma G}\cong\mathcal O_X\rtimes_\gamma G
\]
(\autoref{thm_hao_ng_ps}). Here we need neither amenability of $G$ nor any further restriction on $P$.

The same strategy also applies to actions. For an action $\beta$ of an amenable group $G$ on a product system $X$, with induced action $\gamma$ on $\mathcal O_X$, we show in \autoref{thm:DH-general} that
\[
\mathcal O_{X\rtimes_\beta G}\cong\mathcal O_X\rtimes_\gamma G.
\]
This removes both the row-finiteness assumption and the restriction $P=\mathbb N^k$ from the result of Deaconu and Huang \cite[Theorem 3.5]{deaconu_huang}.

As an application of the isomorphism for coactions, we recover the isomorphism $C^*(\Lambda\times_cG)\cong C^*(\Lambda)\rtimes G$ for skew products of row-finite higher-rank graphs without sources.
\section{Preliminaries}\label{sec_preliminaries}
In this section we fix notation and recall the background on Hilbert $C^*$-modules, multiplier correspondences and product systems that will be used throughout the paper.
\subsection{Hilbert $C^{\ast}$-modules}
For the theory of Hilbert $C^{\ast}$-modules we follow \cite{book_lance} and \cite{book_categorical}. 
\begin{definition}
  Let $A$ be a $C^{\ast}$-algebra. A Hilbert $A$-module is a right $A$-module $X$ equipped with a positive definite $A$-valued sesquilinear form $\langle \cdot, \cdot \rangle_{A}$ satisfying 
\[
\langle x, y.a \rangle_{A} =\langle x, y\rangle_{A} .a\;\; \text{and} \;\; \langle x,y \rangle_{A}^{\ast} =\langle y,x \rangle_{A}\; \text{for all}\;\; x,y\in X, a\in A,
\]
such that $X$ is complete in the norm $\|x\|=\|\langle x, x\rangle_{A} \|^{1/2} $. 
\end{definition}
Let $X$ and $Y$ be two Hilbert $A$-modules. We denote by $\mathcal{L}_{A}(X,Y)$ the set of maps $T: X\rightarrow Y$ which are adjointable, in the sense that there exists $T^{\ast}: Y\rightarrow X$ such that
\[
\langle Tx, y \rangle = \langle x, T^{\ast}(y) \rangle \;\; \text{for all}\;\; x\in X \text{ and } y\in Y.
\]
Adjointable maps are automatically $A$-linear and bounded. When $X=Y$, the space $\mathcal{L}_{A}(X,X)$ is a $C^\ast$-algebra, which we denote by $\mathcal{L}(X)$. 
\begin{definition}
  A $C^{\ast}$-correspondence over $A$ is a Hilbert $A$-module $X$ together with a $*$-homomorphism $\varphi\colon A\to \mathcal{L}(X)$, called the left action. We write $a\cdot x$ for $\varphi(a)x$, where $a\in A$ and $x\in X$. We denote a $C^{\ast}$-correspondence $X$ over $A$ by $(X,A)$.

  A $C^{\ast}$-correspondence $(X,A)$ is called essential if the left action is non-degenerate, i.e., $\overline{\operatorname{span}}\,\{\varphi(A)X\}=X$. It is called faithful if the left action is injective.
\end{definition}
\textbf{Standing assumptions:} Throughout this paper, unless stated otherwise, all $C^*$-correspondences are assumed to be essential and faithful.

For given $x\in X$ and $y\in Y$, consider the operator $\Theta_{y,x}\in \mathcal{L}_A (X,Y)$ defined by $\Theta_{y,x}(z) =y \cdot \langle x, z\rangle$ for $z\in X$. The operator $\Theta_{x,y}$ is called a rank-one operator. The closed linear span of the rank-one operators is denoted by $\mathcal{K}(X,Y)$ and is called the set of compact operators from $X$ to $Y$. In particular, $\mathcal{K}(X)=\mathcal{K}(X,X)$ is a closed ideal in $\mathcal{L}(X)$, and in fact $\mathcal{L}(X)\cong M(\mathcal{K}(X))$.
\begin{definition}\label{def_toeplitz_rep}
  A Toeplitz representation of a $C^{\ast}$-correspondence $(X,A)$ in a $C^{\ast}$-algebra $B$ is a pair $(\psi, \pi)$ consisting of a linear map $\psi : X \to B$ and a $*$-homomorphism $\pi : A \to B$ such that
  \[
    \psi(x \cdot a) = \psi(x)\pi(a), \qquad
    \psi(a \cdot x) = \pi(a)\psi(x),\qquad
    \psi(x)^*\psi(y) = \pi(\langle x, y\rangle_A),
  \]
  for $x,y\in X$ and $a\in A$. Given such a representation, there is a unique $*$-homomorphism $\pi^{(1)} : \k(X) \to B$ which satisfies 
  $$\pi^{(1)}(\Theta_{y,x}) = \psi(y)\psi(x)^*\quad \text{for all } x, y \in X.$$

  We say that $(\psi,\pi)$ is Cuntz--Pimsner covariant if $$\pi^{(1)}(\varphi(a)) = \pi(a) \quad \text{for all } a \in \varphi^{-1}(\k(X)).$$
\end{definition}
There is a $C^*$-algebra $\mathcal{O}_X$, called the Cuntz--Pimsner algebra of $X$, together with a Cuntz--Pimsner covariant representation $(k_X,k_A)$ of $X$ in $\mathcal{O}_X$ which is universal in the following sense \cite{pimsner}:
\begin{itemize}
  \item[(i)] $\mathcal{O}_X$ is generated as a $C^*$-algebra by $k_A(A) \cup k_X(X)$;
  \item[(ii)] for every Cuntz--Pimsner covariant representation $(\psi,\pi)$ of $X$ in a $C^*$-algebra $B$, there is a $*$-homomorphism
    $\psi\times\pi\colon\mathcal{O}_X\to B$ such that
    \[
      (\psi\times\pi) \circ k_X=\psi
      \qquad \text{and} \qquad
      (\psi\times\pi) \circ k_A=\pi.
    \]
\end{itemize}
By (i), the homomorphism $\psi\times\pi$ in (ii) is unique.

For arbitrary correspondences, Katsura \cite[Definition 3.4]{katsura} imposes Cuntz--Pimsner covariance on the ideal $J_X:=\varphi^{-1}(\mathcal{K}(X))\cap(\ker\varphi)^\perp$. Since $\varphi$ is injective, $(\ker\varphi)^\perp=A$, so $J_X$ coincides with $I_X:=\varphi^{-1}(\mathcal{K}(X))$. Hence, Katsura's and Pimsner's definitions agree for the correspondences in this paper, and so do the corresponding Cuntz--Pimsner algebras.
\subsection*{Tensor products of Hilbert $C^{\ast}$-modules}
Product systems and Coactions involve two kinds of tensor products of Hilbert modules, which we now recall; see \cite{book_lance} for details. 
\begin{enumerate}
  \item \emph{External tensor product.} Let $(X,A)$ and $(Y,B)$ be Hilbert $C^*$-modules. The external tensor product $X\otimes Y$ is the Hilbert $(A\otimes B)$-module obtained by completing the algebraic tensor product with respect to the inner product
    \[
      \langle x \otimes y, x' \otimes y' \rangle
      = \langle x, x' \rangle_A \otimes \langle y, y' \rangle_B
      \qquad (x, x' \in X,\ y, y' \in Y),
    \]
    where $A\otimes B$ denotes the minimal tensor product. For example, if $A$ is a $C^*$-algebra and $\H$ is a Hilbert space, the external tensor product of $(A, A)$ and $(\H, \mathbb{C})$ is the Hilbert $A$-module $A\otimes \H$.
  \item \emph{Internal tensor product.} Let $X$ be a Hilbert $A$-module, let $Y$ be a Hilbert $B$-module and let $\varphi\colon A\to \mathcal{L}_B(Y)$ be a $*$-homomorphism. The internal
    tensor product $X\otimes_{\varphi} Y$ is the Hilbert $B$-module obtained from the algebraic tensor product by balancing over $A$ and completing with respect to
    \[
      \langle x \otimes y, x' \otimes y' \rangle
      = \langle y, \varphi(\langle x, x'\rangle_A)\, y' \rangle_B .
    \]
    When $Y$ is a $C^*$-correspondence over $A$ (so $B=A$), we write $X\otimes_{A} Y$. In this paper we mostly use internal tensor products of correspondences over the same $C^*$-algebra.
\end{enumerate}
We now recall the analogue of the multiplier algebra for $C^\ast$-correspondences.
\begin{theorem}\cite[Corollary 1.13]{book_categorical}\label{multiplier_correspondence}
Let $X$ be a $C^{\ast}$-correspondence over $A$. Then $M(X):=\mathcal{L}_{A}(A,X)$  is $C^{\ast}$-correspondence over $M(A)$ with the operations
\begin{enumerate}
  \item $(T. m)a=T( m(a))$,
  \item $(n.T)(a)=\overline{\varphi}(n)(T(a))$,
  \item $\langle T,S \rangle_{M(A)}= T^{\ast}\circ S$,
\end{enumerate}
for $m,n\in M(A)$, $T,S\in \mathcal{L}_{A}(A,X)$ and $a\in A$, where $\overline{\varphi}:\ M(A)\to \mathcal{L}(X)$ is the strictly continuous extension of (non-degenerate) left action $\varphi$ to $M(A)$. 
\end{theorem}
The $C^{\ast}$-correspondence $M(X)$ is called the multiplier correspondence of $X$ over $M(A)$. We regard $X$ as a subspace of $M(X)$ via $x\mapsto(a\mapsto x\cdot a)$.
\begin{definition}\cite[Definition 1.16]{book_categorical}\label{homo_correspondence}
  Let $(X,A)$ and $(Y,B)$ be $C^{\ast}$-correspondences, and let $\pi: A\rightarrow M(B)$ be a $*$-homomorphism. A linear map $\Phi: X\rightarrow M(Y)$ is called a $\pi$-compatible $C^{\ast}$-correspondence homomorphism if 
\begin{enumerate}
\item $\Phi(a.x) =\pi(a) \Phi(x)$,
\item $\Phi(x.a) = \Phi(x) \pi(a)$,
\item $\pi (\langle x,y \rangle_{A}) =\langle \Phi (x), \Phi(y) \rangle_{M(B)}$,
\end{enumerate}
for all $x,y\in X$ and $a\in A$. We say $(\Phi, \pi)$ is a $C^{\ast}$-correspondence homomorphism from $(X,A)$ to $(M(Y), M(B))$. And we say a $C^{\ast}$-correspondence homomorphism $(\Phi, \pi)$ is non-degenerate if both $\Phi$ and $\pi$ are non-degenerate, i.e., 
$$\overline{\operatorname{span}}\{\pi(A).B\}=B\quad \text{and}\quad \overline{\operatorname{span}}\{\Phi(X).B\}=Y.$$
\end{definition}
\begin{prop}\cite[Theorem 1.30]{book_categorical}\label{prop_extend_corres_homo}
  Let $(\Phi, \pi)$ be a non-degenerate $C^{\ast}$-correspondence homomorphism from $(X,A)$ to $(M(Y), M(B))$. Then $\Phi$ extends uniquely to a strictly continuous $C^{\ast}$-correspondence homomorphism 
  $$(\overline{\Phi},\overline{\pi}):(M(X), M(A)) \to (M(Y), M(B)).$$
\end{prop}
\begin{rem}\label{rem:degenerate}
The Proposition above cannot be applied to the universal Cuntz--Pimsner
representation in general. Although $k_A\colon A\to\mathcal O_X$ is nondegenerate when $X$ is
essential, the module map need not be: $\overline{\operatorname{span}}\,k_X(X)\,\mathcal O_X$ is
only a closed right ideal of $\mathcal O_X$. To extend such representations to
multipliers, we use the relative multipliers.
\end{rem}
\begin{definition}
  Let $(X,A)$ be a $C^*$-correspondence with left action $\varphi \colon A\to\mathcal L(X)$. The
   \emph{relative multipliers} of $X$ are
\[
M_{A}(X):=\{\,m\in M(X)=\mathcal L_A(A,X):\ \varphi (a)\circ m\in X\quad \text{for all } a\in A\,\}.
\]
  Since $m\circ a\in X$ for every $m\in M(X)$ and $a\in A$, this is the space of multipliers that
  multiply $A$ into $X$ on both sides. Note that $X\subseteq M_{A}(X)$ and $M_{A}(A)=M(A)$.
\end{definition}
If $X$ is essential, then $M_A(X)$ is an $M(A)$-correspondence \cite[Lemma A.19]{DKQ_Group_action_topological_graph}.
Similarly, for a nondegenerate homomorphism $\pi\colon A\to M(B)$, the \emph{relative multipliers}
of $B$ are
\[
M_A(B):=\{\,m\in M(B):\ \pi(A)\,m\cup m\,\pi(A)\subseteq B\,\},
\]
a $C^*$-subalgebra of $M(B)$ containing $B$; when $B=A$ and $\pi$ is the inclusion,
$M_A(A)=M(A)$. We now recall the extension result that will be used repeatedly in \autoref{sec_hao_ng}.

We shall also need a second, different kind of restricted multiplier algebra, which appears in the
invariance condition for coactions. Following \cite{coaction_quigg}, for an ideal $J$ of a
$C^*$-algebra $B$ we set
\[
M(B;J):=\{\,m\in M(B):\ mB\cup Bm\subseteq J\,\}.
\]
This is an ideal of $M(B)$ containing $J$, and is used only in \autoref{thm_coaction_X} and \autoref{thm_hao_ng_ps}.
\begin{theorem}\cite[Corollary A.14]{DKQ_Group_action_topological_graph}\label{thm:relative-extension}
  Let $(X,A)$ be a nondegenerate $C^{\ast}$-correspondence, and let $(\psi,\pi)\colon X\to B$ be a Toeplitz
representation with $\pi$ nondegenerate. Then:
\begin{enumerate}
\item $(\psi,\pi)$ extends uniquely to an $A$-strictly continuous Toeplitz representation
      $(\overline{\psi},\overline{\pi})$ from the $M(A)$-correspondence $M_A(X)$ to $M_A(B)$.
\item $\psi^{(1)}\colon\mathcal K(X)\to B$ extends uniquely to an $A$-strictly continuous homomorphism
      $$\overline{\psi^{(1)}}\colon M_A(\mathcal K(X))\to M_A(B).$$
\end{enumerate}
Moreover, we have:
\begin{enumerate}
\item[(a)] $\overline{\psi^{(1)}}(n\cdot m)=\overline{\pi}(n)\,\overline{\psi^{(1)}}(m)$ and
           $\overline{\psi^{(1)}}(m\cdot n)=\overline{\psi^{(1)}}(m)\,\overline{\pi}(n)$ for all
           $n\in M(A)$ and $m\in M_A(\mathcal K(X))$;
\item[(b)] $\overline{\psi^{(1)}}(mn^*)=\overline{\psi}(m)\,\overline{\psi}(n)^*$ for all
           $m,n\in M_A(X)$.
\end{enumerate}
\end{theorem}
We use the following special case of \cite[Proposition 1.34]{book_categorical}, with a single coefficient map.
\begin{theorem}\cite[Proposition 1.34]{book_categorical}\label{thm_map_tensor_extend}
  Let $(X,A)$, $(Y,A)$ be $C^*$-correspondences, let $(Z,B)$, $(W,B)$ be
  $C^*$-correspondences, and let $\pi\colon A\to M(B)$ be a $*$-homomorphism.
  If $\Phi\colon X\to M(Z)$ and $\Psi\colon Y\to M(W)$ are $\pi$-compatible
  $C^*$-correspondence homomorphisms, then there is a $\pi$-compatible
  $C^*$-correspondence homomorphism
  \[
    \Phi\otimes_A\Psi\colon X\otimes_A Y\to M(Z\otimes_B W)
  \]
  such that $(\Phi\otimes_A\Psi)(x\otimes y)=\Phi(x)\otimes\Psi(y)$ for all
  $x\in X$ and $y\in Y$. If $\Phi$ and $\Psi$ are nondegenerate, then so is
  $\Phi\otimes_A\Psi$.
\end{theorem}
\begin{rem}\label{def:phiq-id}
Let $(X,A)$ be an essential $C^*$-correspondence with left action $\varphi\colon A\to\mathcal L(X)$, let $\H$ be a Hilbert space. Identify $\mathcal K_A(A\otimes \H)\cong A\otimes \mathcal K(\H)$ and $\mathcal L_A(A\otimes \H)\cong M(A\otimes \mathcal K(\H))$. Define the $*$-homomorphism $\varphi\otimes\mathrm{id}\colon A\otimes \mathcal K(\H)\longrightarrow \mathcal L_A(X\otimes \H)$ given by
\[
  (\varphi\otimes\mathrm{id})(a\otimes T)(x\otimes\xi)=\varphi(a)x\otimes T(\xi).
\]
Since $X$ is essential, $\varphi\otimes\mathrm{id}$ is nondegenerate, so it
extends uniquely to a $*$-homomorphism
\[
  \overline{\varphi\otimes\mathrm{id}}\colon M(A\otimes \mathcal K(\H))=\mathcal L_A(A\otimes \H)
  \longrightarrow \mathcal L_A(X\otimes \H)
\]
defined by $\overline{\varphi\otimes\mathrm{id}}(m)\circ(\varphi\otimes\mathrm{id})(n)=(\varphi\otimes\mathrm{id})(mn)$ for all $m\in M(A\otimes \mathcal K(\H))$ and $n\in A\otimes \mathcal K(\H)$.
\end{rem}
In the presence of a Hilbert space $\H$, it is convenient to realize $M(X\otimes\mathcal{K}(\H))$ concretely as a space of adjointable operators, which is what the following lemma does.
\begin{lemma}\cite[Lemma B.1, Proposition B.3]{kim_coactions} \label{iso_multiplier_adjointable}
  The Banach space $\mathcal{L}_A(A\otimes \H, X\otimes \H)$ is a $C^{\ast}$-correspondence over $\mathcal{L}_A(A\otimes \H)$ with the following operations:
  \begin{enumerate}
     \item for $m\in \mathcal{L}_A(A\otimes \H, X\otimes \H)$ and $l\in \mathcal{L}_A(A\otimes \H)$, the right action is $m\cdot l=m\circ l$;
     \item for $m,n\in \mathcal{L}_A(A\otimes \H, X\otimes \H)$, the inner product is $\langle m,n \rangle_{\mathcal{L}_A(A\otimes \H)}=m^{\ast}\circ n$;
     \item for $l\in \mathcal{L}_A(A\otimes \H)$ and $m\in \mathcal{L}_A(A\otimes \H, X\otimes \H)$, the left action is $l\cdot m=\overline{\varphi\otimes \mathrm{id}}(l)\circ m$.
  \end{enumerate}
  Moreover, there is an isomorphism between $\mathcal{L}_A(A\otimes \H, X\otimes \H)$ and $M(X\otimes \k(\H))$.
\end{lemma}
The crossed product of a correspondence by a coaction is constructed using the regular representation, so we next describe how $\mathrm{id}_X \otimes\lambda$ acts on $X\otimes C^*(G)$.
\begin{rem}\label{rem_id_lambda}
  Let $X$ be a $C^{\ast}$-correspondence over $A$, let $G$ be a locally compact group, and let $\lambda$ be the left regular representation of $G$. Then there is a natural $C^{\ast}$-correspondence homomorphism 
  $$\mathrm{id}_X \otimes \lambda:X\otimes C^*(G)\to \mathcal L_A(A\otimes L^2(G), X\otimes L^2(G)),$$
  compatible with $\mathrm{id}_A \otimes \lambda:A\otimes C^*(G)\to \mathcal L_A(A\otimes L^2(G))$, such that for all $x\in X$, $f\in C^*(G)$, and $a\otimes \xi \in A\otimes L^2(G)$
$$(\mathrm{id}_X \otimes \lambda)(x\otimes f)(a\otimes \xi) = xa\otimes \lambda(f)\xi.$$

Since $\lambda\colon C^*(G)\to B(L^2(G))$ is nondegenerate and $\lambda(C^*(G))\mathcal{K}(L^2(G))$ is dense in $\mathcal{K}(L^2(G))$, the pair $(\mathrm{id}_X\otimes\lambda,\mathrm{id}_A\otimes\lambda)$ is nondegenerate, where we identify the target with $M(X\otimes\mathcal{K}(L^2(G)))$ via \autoref{iso_multiplier_adjointable}. By \autoref{prop_extend_corres_homo} it extends uniquely to a correspondence homomorphism
$$\overline{\mathrm{id}_X\otimes \lambda}: M(X\otimes C^*(G))\to \mathcal L_A(A\otimes L^2(G), X\otimes L^2(G)).$$
\end{rem}
We now turn to product systems, the main objects of this paper.
\subsection{Product systems of Hilbert $C^{\ast}$-correspondences}
Throughout this paper, $P$ denotes a countable semigroup with identity $e$.
\begin{definition}\cite[Definition 2.1]{fowler_product_systems}
  Let $P$ be a semigroup and $p : X \to P$ be a family of Hilbert $C^{\ast}$-correspondences over $A$. Write $X_s$ for the fibre $p^{-1}(s)$ over $s \in P$, and $\varphi_s : A \to \mathcal{L}(X_s)$ for the homomorphism which defines the left action of $A$ on $X_s$. We say that $X$ is a product system over $P$ if 
  \begin{enumerate}
    \item $X$ is a semigroup and $p$ is a semigroup homomorphism;
    \item for each $s, t \in P \setminus \{e\}$ the map $(x, y)\mapsto xy$ from $X_s \times X_t$ to $X_{st}$ extends to an isomorphism of the Hilbert $C^{\ast}$-correspondences $X_s \otimes_A X_t$ and $X_{st}$;
    \item $X_e = A$, with its usual right Hilbert module structure and $\varphi_e(a)b = ab$ for $a, b \in A$, and the multiplications $X_e \times X_s \to X_s$ and $X_s \times X_e \to X_s$ satisfy
  $$ax = \varphi_s(a)x,\quad xa = x \cdot a \quad \text{ for } a \in X_e \text{ and } x \in X_s.$$
  \end{enumerate}
  We denote a product system $X$ over $P$ by $(X,P)$.
\end{definition}
\begin{rem}
  ~\begin{enumerate}
     \item In general, the multiplication $X_e\times X_s\to X_s$ need not induce an isomorphism from $X_e\otimes_A X_s$ to $X_s$, unless $X_s$ is essential as a left $A$-module. By our standing assumption this is always the case.
     \item Associativity of the multiplication in $X$ implies that $\varphi_{st}(a) =\varphi_s(a) \otimes_A \mathrm{id}_{X_t}$ for all $a \in A$; that is, $\varphi_{st}(a)(xy) = (\varphi_s(a)x)y$     
     for all $x \in X_s$ and $y \in X_t$.
     \item Some of the fibres $X_s$ may be zero.
  ~\end{enumerate}
\end{rem}
Our main example comes from higher-rank graphs, which were introduced by Kumjian and Pask in \cite{kumjian_higher_rank_graph}. For a $k$-graph $(\Lambda,d)$ and $n\in\mathbb{N}^k$ we write $\Lambda^n=d^{-1}(n)$ and $\Lambda^n v=\{\lambda\in\Lambda^n : s(\lambda)=v\}$ for $v\in\Lambda^0$.
\begin{example}\label{ex_higher_rank_graph}
    Let $(\Lambda, d)$ be a row-finite $k$-graph with no sources. Let $X_{0}(\Lambda)=C_0(\Lambda^{0})$, and for $n\in \mathbb{N}^k$ define on $C_c(\Lambda^{n})$ a right action of $X_0(\Lambda)$, an $X_0(\Lambda)$-valued inner product, and a left action of $X_0(\Lambda)$ by
    $$(x.a)(\omega)=x(\omega)a(s(\omega)),\qquad
          \langle x,y \rangle(v)=\sum\limits_{\omega \in \Lambda^{n}: s(\omega)=v} \overline{x(\omega)}y(\omega),\qquad
      (a.x)(\omega)=a(r(\omega))x(\omega).$$
    The completion of $C_c(\Lambda^{n})$ with respect to the norm $\|x\|=\|\langle x, x\rangle \|^{1/2}$ is denoted by $X_{n}(\Lambda)$. Then, $(X_{n}(\Lambda), X_{0}(\Lambda))$ is a Hilbert $C^{\ast}$-correspondence. Then, $(X_n(\Lambda),X_0(\Lambda))$ is a Hilbert $C^*$-correspondence. It is essential, since
    $\chi_{r(\omega)}\cdot\chi_\omega=\chi_\omega$ for $\omega\in\Lambda^n$, and faithful: if $a\cdot x=0$
    for all $x$, then $a(r(\omega))=0$ for all $\omega\in\Lambda^n$, so $a=0$ because $\Lambda$ has no sources.
    
    Let $X(\Lambda)=\bigsqcup_{n\in \mathbb{N}^k} X_{n}(\Lambda)$ and, let $p: X(\Lambda)\to \mathbb{N}^k$ be given by $p(x)=n$ for $x\in X_n(\Lambda)$. We define multiplication on $X(\Lambda)$ as follows: for $x\in X_{n}(\Lambda)$ and $y\in X_{m}(\Lambda)$, define $xy\in X_{n+m}(\Lambda)$ by
\begin{equation*}
    (xy)(\omega)=x(\tau)y(\nu)  
\end{equation*}
where $\omega=\tau\nu$ is the unique factorization of the path $\omega$ with $\tau\in \Lambda^n$ and $\nu\in \Lambda^m$. For $x_{1}, x_{2}\in X_{n}(\Lambda)$ and $y_{1}, y_{2}\in X_{m}(\Lambda)$ we have  
\begin{align*}
    \langle x_{1}\otimes y_{1}, x_{2}\otimes y_{2} \rangle v & = \langle y_{1}, \langle x_{1}, x_{2}\rangle . y_{2}\rangle v \\
    & = \sum\limits_{\nu\in \Lambda^{m}(v)} \overline{y_{1}(\nu)} (\langle x_{1}, x_{2}\rangle. y_{2})(\nu) \\
    & = \sum\limits_{\nu\in \Lambda^{m}(v)} \overline{y_{1}(\nu)} (\langle x_{1}, x_{2}\rangle (r(\nu))) y_{2}(\nu) \\
    & = \sum\limits_{\nu\in \Lambda^{m}(v)} \overline{y_{1}(\nu)} \left( \sum\limits_{\tau\in \Lambda^{n}(r(\omega))} \overline{x_{1}(\tau)} x_{2}(\tau) \right) y_{2}(\nu)\\ 
    & = \sum\limits_{\omega \in \Lambda^{m}(s(\omega)), \tau\in \Lambda^{n}(r(\omega))} \overline{(x_{1}(\tau)y_{1}(\nu))} (x_{2}(\tau)y_{2}(\nu))\\
    & = \sum\limits_{\omega=\tau\nu\in \Lambda^{n+m}(v)} \overline{(x_{1}y_{1})(\omega)} (x_{2}y_{2})(\omega)= \langle x_{1}y_{1}, x_{2}y_{2} \rangle.
\end{align*}
Hence, the multiplication map extends to an isometric linear map of $C^{\ast}$-correspondence $X_n(\Lambda)\otimes_{X_0(\Lambda)} X_m(\Lambda)$ to $X_{n+m}(\Lambda)$. Moreover, the multiplication map is surjective, and hence an isomorphism of $C^{\ast}$-correspondences. Therefore, $(X(\Lambda),\N^k)$ is a product system.
\end{example}
\begin{example}\label{ex_tensor_B}
  Let $(X,P)$ be a product system, and $B$ be a $C^{\ast}$-algebra. Then there is a natural product system $(X\otimes B, P)$ with fibres $X_s \otimes B$ and multiplication $(x \otimes b)(y \otimes c) = xy \otimes bc$ for $x \in X_s$, $y \in X_t$, and $b, c \in B$. The left action of $A \otimes B$ on $X_s \otimes B$ is given by $(a \otimes b)(x \otimes c) = ax \otimes bc$ for $a \in A$, $b, c \in B$, and $x \in X_s$. The multiplication extends to an isomorphism $(X_s\otimes B)\otimes_{A\otimes B}(X_t\otimes B)\cong(X_s\otimes_A X_t)\otimes B  \cong X_{st}\otimes B$, because $B\otimes_B B\cong B$.
\end{example}
 The following result follows directly from \autoref{thm_map_tensor_extend}.
\begin{cor}\label{inclusion_multiplier}
  Let $(X, P)$ be a product system and $B$ be a $C^{\ast}$-algebra, let $\pi:A\to M(A\otimes B)$ be a $\ast$-homomorphism. Let $\Phi_p:X_p\to M(X_p\otimes B)$ and $\Phi_q:X_q\to M(X_q\otimes B)$ be $\pi$-compatible $C^{\ast}$-correspondence homomorphisms. Then there is a unique $\pi$-compatible $C^{\ast}$-correspondence homomorphism 
  $$\Phi_p\otimes\Phi_q:X_p\otimes_A X_q\to M((X_p\otimes B) \otimes_{A\otimes B} (X_q\otimes B))$$ such that $(\Phi_p\otimes\Phi_q)(x\otimes y) = \Phi_p(x)\otimes \Phi_q(y)\quad \text{for all } x \in X_p \text{ and } y \in X_q.$ 
\end{cor}
\begin{proof}
  Apply \autoref{thm_map_tensor_extend} with $Z=X_p\otimes B$, $W=X_q\otimes B$, and $A\otimes B$ in place of $B$.
\end{proof}
\begin{rem}\label{rem_mult_multipliers}
  The multiplication isomorphism $(X_p\otimes B)\otimes_{A\otimes B}(X_q\otimes B)\cong X_{pq}\otimes B$ of \autoref{ex_tensor_B} is a nondegenerate correspondence isomorphism, so by \autoref{prop_extend_corres_homo} it extends to the multiplier correspondences. Composing this extension with $\Phi_p\otimes\Phi_q$ we obtain, for $x\in X_p$ and $y\in X_q$, an element of $M(X_{pq}\otimes B)$, which we denote by $\Phi_p(x)\Phi_q(y)$. This product will be used in the definition of a coaction on a product system in Section~\ref{sec_coactions}.
\end{rem}
Next we recall the representations of a product system and its Cuntz--Pimsner algebra.
\begin{definition}\cite[Definition 2.5]{fowler_product_systems}
  Let $X$ be a product system over $P$ and let $B$ be a $C^*$-algebra. A map $\psi \colon X \to B$, with restrictions $\psi_s:=\psi|_{X_s}$, is a Toeplitz representation of $X$ if
  \begin{enumerate}
     \item for each $p \in P$, $(\psi_p, \psi_e)$ is a Toeplitz representation of $X_p$, and
     \item $\psi(xy) = \psi(x)\psi(y)$ for $x, y \in X$.
  \end{enumerate}
If in addition for each $p \in P$, $(\psi_p, \psi_e)$ is Cuntz--Pimsner covariant, we say that $\psi$ is Cuntz--Pimsner covariant.
\end{definition}
\begin{theorem}\cite[Proposition 2.9]{fowler_product_systems}
Let $(X,P)$ be a product system. Then, there is a $C^*$-algebra $\mathcal{O}_X$, called the Cuntz--Pimsner algebra of $X$, together with a Cuntz--Pimsner covariant representation $k=(k_p)_{p\in P}$ of $X$ in $\mathcal{O}_X$, which is universal in the following sense:
\begin{itemize}
    \item[(i)] $\mathcal{O}_X$ is generated as a $C^*$-algebra by $\bigcup_{p\in P} k_p(X_p)$;
    \item[(ii)] for every Cuntz--Pimsner covariant representation $\psi=(\psi_p)_{p\in P}$ of $X$ in a $C^*$-algebra $B$, there is a $*$-homomorphism $\Pi_{\psi}$ of $\mathcal{O}_X$ into $B$ such that
    \[
        \psi_p = \Pi_{\psi} \circ k_p\qquad \text{for all } p \in P.
    \]
\end{itemize}
\end{theorem}
Observe that, by \cite[Definition 2.12]{fowler_product_systems} the universal Cuntz--Pimsner representation $k:X\to \mathcal{O}_X$ is nondegenerate, i.e., $k_e:A\to \mathcal{O}_X$ is nondegenerate.

Next we relate the universal representation of product system $X$ to the universal representation of individual fibers $X_p$. This lets us transfer results about single correspondences to $\mathcal{O}_X$.
\begin{lemma}\label{lem_hom(Xp,X)}
  Let $X$ be a product system over $P$. For $p\in P$, let $(k_{X_p},k_A^p) : (X_p,A) \to \mathcal{O}_{X_p}$ be the universal Cuntz--Pimsner covariant representation of $X_p$ in $\mathcal{O}_{X_p}$. And take $k=(k_p)_{p\in P}$ be the universal Cuntz--Pimsner covariant representation of $X$ in $\mathcal{O}_{X}$.
   \begin{enumerate}
    \item There is a unique $*$-homomorphism $i_p \colon \mathcal{O}_{X_p} \to \mathcal{O}_{X}$ such that $i_p\circ k_{X_p}=k_p$ and $i_p\circ k_A^p=k_e$, that is, the
      following diagrams commute:
      \[
        \xymatrix{
        X_p \ar[rr]^{k_p} \ar[dr]_{k_{X_p}} && \mathcal{O}_{X} \\
        & \mathcal{O}_{X_p} \ar[ur]_{i_p} &
        }
        \qquad\qquad
        \xymatrix{
        A \ar[rr]^{k_e} \ar[dr]_{k_A^p} && \mathcal{O}_{X} \\
        & \mathcal{O}_{X_p} \ar[ur]_{i_p} &
        }
      \]
    \item The homomorphism $i_p$ is nondegenerate.
    \item For every $C^*$-algebra $C$, the homomorphism $i_p\otimes\mathrm{id}_C$ extends uniquely to
          a strictly continuous $*$-homomorphism $\overline{i_p\otimes\mathrm{id}}\colon M(\mathcal O_{X_p}\otimes C)
          \to M(\mathcal O_X\otimes C)$. Moreover, the maps $k_p\otimes\mathrm{id}_C$ and
          $k_{X_p}\otimes\mathrm{id}_C$ extend to maps
      \[
        \overline{k_p\otimes\mathrm{id}}\colon M_{A\otimes C}(X_p\otimes C)\to M(\mathcal O_X\otimes C),\qquad
        \overline{k_{X_p}\otimes\mathrm{id}}\colon M_{A\otimes C}(X_p\otimes C)\to M(\mathcal O_{X_p}\otimes C)
      \]
         as in \autoref{thm:relative-extension}, and $\overline{k_p\otimes\mathrm{id}}=\overline{i_p\otimes\mathrm{id}}\circ\overline{k_{X_p}\otimes\mathrm{id}}$.
  \end{enumerate}
\end{lemma}
\begin{proof}
  ~\begin{enumerate}
    \item By definition, $(k_p,k_e)$ is a Cuntz--Pimsner covariant representation of $X_p$ in $\mathcal{O}_X$, so the universal property of $\mathcal{O}_{X_p}$ gives $i_p$. Uniqueness holds because $\mathcal{O}_{X_p}$ is generated by $k_{X_p}(X_p)\cup k_A^p(A)$.
    \item Using (1) and the nondegeneracy of $k_e$, we get
  \[
    \overline{\operatorname{span}}\, i_p(\mathcal{O}_{X_p}) \mathcal{O}_{X}
    \supseteq \overline{\operatorname{span}}\, i_p(k_A^p(A))\mathcal{O}_{X}
    = \overline{\operatorname{span}}\,k_e(A)\mathcal{O}_{X} = \mathcal{O}_{X}.
  \]
  \item By (2), $i_p\otimes\mathrm{id}_C$ is nondegenerate, so it extends uniquely to a strictly continuous homomorphism of the multiplier algebras. The pair $(k_p\otimes\mathrm{id}_C,\,k_e\otimes\mathrm{id}_C)$ is a Toeplitz representation of the essential correspondence $(X_p\otimes C,A\otimes C)$ in $\mathcal O_X\otimes C$, and $k_e\otimes\mathrm{id}_C$ is nondegenerate because $k_e$ is. Hence,        \autoref{thm:relative-extension} gives $\overline{k_p\otimes\mathrm{id}}$ on $M_{A\otimes C}(X_p\otimes C)$. The same argument applies to $(k_{X_p}\otimes\mathrm{id},k_A\otimes\mathrm{id})$ in $\mathcal O_{X_p}\otimes C$. For $m\in M_{A\otimes C}(X_p\otimes C)$ and $b\in A\otimes C$,
     \[
        \overline{i_p\otimes\mathrm{id}}\big(\overline{k_{X_p}\otimes\mathrm{id}}(m)\big)(k_e\otimes\mathrm{id})(b)
        =(i_p\otimes\mathrm{id})\big((k_{X_p}\otimes\mathrm{id})(mb)\big)=(k_p\otimes\mathrm{id})(mb),
     \]
        and since $k_e\otimes\mathrm{id}$ is nondegenerate, the factorization follows.
  \end{enumerate}
\end{proof}
\begin{lemma}\label{lem:com_kp_kq}
    Let $C$ be a $C^*$-algebra, and write $\overline{k_p\otimes\mathrm{id}}$ for the extensions to $M_{A\otimes C}(X_p\otimes C)$ from \autoref{lem_hom(Xp,X)}. Let $\Phi_p\colon X_p\to M(X_p\otimes C)$ and $\Phi_q\colon X_q\to M(X_q\otimes C)$ be $\pi$-compatible correspondence homomorphisms, for some $\pi\colon A\to M(A\otimes C)$, such that
  \[
    \Phi_p(X_p)\subseteq M_{A\otimes C}(X_p\otimes C)
    \quad\text{and}\quad
    \Phi_q(X_q)\subseteq M_{A\otimes C}(X_q\otimes C).
  \]
    Then, for $x\in X_p$ and $y\in X_q$, we have $\Phi_p(x)\Phi_q(y)\in MM_{A\otimes C}(X_{pq}\otimes C)$ and
  \[
    \overline{k_p\otimes\mathrm{id}}\big(\Phi_p(x)\big)\,
    \overline{k_q\otimes\mathrm{id}}\big(\Phi_q(y)\big)
    =\overline{k_{pq}\otimes\mathrm{id}}\big(\Phi_p(x)\Phi_q(y)\big).
   \]
\end{lemma}
\begin{proof}
    Since $k$ is multiplicative, so is $k\otimes\mathrm{id}$ on the product system $X\otimes C$, that is for $u\in X_p\otimes C$ and $w\in X_q\otimes C$ we have,
  \begin{equation*}\label{eq:k-mult-C}
    (k_p\otimes\mathrm{id})(u)\,(k_q\otimes\mathrm{id})(w)=(k_{pq}\otimes\mathrm{id})(uw).
  \end{equation*}
    Now we show that $\Phi_p(x)\Phi_q(y)$ is a relative multiplier. Let $b\in A\otimes C$. Since the multiplication is a bimodule map, $b\cdot\big(\Phi_p(x)\Phi_q(y)\big) =\big(b\cdot\Phi_p(x)\big)\Phi_q(y)$, and $u:=b\cdot\Phi_p(x)\in X_p\otimes C$ by hypothesis. By Cohen--Hewitt factorization, $u=u'\cdot c$ with $u'\in X_p\otimes C$ and $c\in A\otimes C$, so $u\,\Phi_q(y)=u'\big(c\cdot\Phi_q(y)\big)$ with $c\cdot\Phi_q(y)\in X_q\otimes C$. Hence $b\cdot\big(\Phi_p(x)\Phi_q(y)\big)\in X_{pq}\otimes C$, and so all three extensions in the statement are defined. And $\Phi_p(x)\Phi_q(y)\in M_{A\otimes C}(X_{pq}\otimes C)$.

    Now, let $b\in A\otimes C$. Since the fibres are essential, Cohen--Hewitt factorization gives $c\in A\otimes C$ and $w\in X_q\otimes C$ with $\Phi_q(y)b=c\cdot w$. Then $\big(\Phi_p(x)\Phi_q(y)\big)b=(\Phi_p(x)c)\,w$ by the construction of the product in \autoref{inclusion_multiplier} and \autoref{rem_mult_multipliers}, with $\Phi_p(x)c\in X_p\otimes C$. Using the compatibility of the extensions with the module actions, we get
 \begin{align*}
    \overline{k_p\otimes\mathrm{id}}(\Phi_p(x))\,\overline{k_q\otimes\mathrm{id}}(\Phi_q(y))\,(k_e\otimes\mathrm{id})(b)
    &=\overline{k_p\otimes\mathrm{id}}(\Phi_p(x))\,(k_q\otimes\mathrm{id})(c\cdot w)\\
    &=\overline{k_p\otimes\mathrm{id}}(\Phi_p(x))\,(k_e\otimes\mathrm{id})(c)\,(k_q\otimes\mathrm{id})(w)\\
    &=(k_p\otimes\mathrm{id})(\Phi_p(x)c)\,(k_q\otimes\mathrm{id})(w)\\
    &=(k_{pq}\otimes\mathrm{id})\big((\Phi_p(x)c)\,w\big)\\
    &=(k_{pq}\otimes\mathrm{id})\big((\Phi_p(x)\Phi_q(y))\,b\big)\\
    &=\overline{k_{pq}\otimes\mathrm{id}}\big(\Phi_p(x)\Phi_q(y)\big)\,(k_e\otimes\mathrm{id})(b).
\end{align*}
Since $k_e\otimes\mathrm{id}$ is nondegenerate, the two multipliers agree.
\end{proof}
\section{Group actions on correspondences and product systems}
In this section we recall group actions on correspondences and product systems, their crossed products, and the corresponding Hao--Ng isomorphisms. Our results in Sections~\ref{sec_coactions} and~\ref{sec_hao_ng} are dual to these: we replace actions by coactions.

Throughout, $G$ denotes a locally compact Hausdorff group with a fixed left Haar measure.
\subsection{Group actions on correspondences}
The following definitions and results about group actions on $C^{\ast}$-correspondences are taken from \cite{hao_ng_iso}.
\begin{definition}
  Let $G$ be a locally compact group and $(X,A)$ a $C^{\ast}$-correspondence. An action of $G$ on $(X,A)$ is a pair $(\beta, \alpha)$ with the following properties:
  \begin{enumerate}
    \item $\alpha$ is a strongly continuous action of $G$ on $A$ by $C^{\ast}$-automorphisms;
    \item $\beta$ is a strongly continuous action of $G$ on $X$ by surjective $\C$-linear isometries;
    \item for all $s \in G$, $a \in A$, and $x, y \in X$,
          $$\langle \beta_s(x), \beta_s(y)\rangle_A = \alpha_s(\langle x, y\rangle_A),\qquad \beta_s(xa) = \beta_s(x)\alpha_s(a),\qquad \beta_s(ax) = \alpha_s(a)\beta_s(x).$$
  \end{enumerate}
\end{definition}
An action of $G$ on $X$ gives rise to a crossed product correspondence over $A\rtimes_\alpha G$, which plays the role of the crossed product in the setting of $C^{\ast}$-correspondences.
\begin{definition}\label{def_crossed_product_action_corres}
  Let $(\beta, \alpha)$ be an action of a locally compact group $G$ on a $C^{\ast}$-correspondence $(X,A)$. The crossed product $X \rtimes_\beta G$ of $X$ by $G$ is defined as the completion of the $C_c(G, A)$-$C^{\ast}$-correspondence $C_c(G,X)$, and its $(A \rtimes_\alpha G)$-correspondence structure is uniquely determined by the following operations:
 \begin{enumerate}
    \item $(f \cdot \zeta)(s) = \displaystyle\int_G f(t)\cdot\beta_t(\zeta(t^{-1}s))\,dt$,
    \item $(\zeta \cdot f)(s) = \displaystyle\int_G\zeta(t)\cdot\alpha_t(f(t^{-1}s))\,dt$,
    \item $\langle \zeta, \eta \rangle_{A\rtimes_\alpha G}(s)
      = \displaystyle\int_G\alpha_{t^{-1}} \big(\langle \zeta(t), \eta(ts)\rangle_A\big)\, dt$,
  \end{enumerate}
  for all $f \in C_c(G, A)$, $\zeta, \eta \in C_c(G,X)$ and $s \in G$.
\end{definition}
 When $X=A$ with the trivial correspondence structure and $\beta=\alpha$, the crossed product $X \rtimes_\beta G$ is just the crossed product $A\rtimes_\alpha G$.

 Since the action is compatible with all the operations of $X$, it is compatible with the defining relations of $\mathcal{O}_X$, and therefore passes to the Cuntz--Pimsner algebra.
\begin{prop}\cite[Lemma 2.6]{hao_ng_iso}\label{prop_hao_ng_induced_action}
  Let $(\beta,\alpha)$ be an action of $G$ on a $C^*$-correspondence $(X,A)$. Then there is a unique strongly continuous action $\gamma$ of $G$ on $\mathcal{O}_X$ such that
  \[
    \gamma_s(k_A(a)) = k_A(\alpha_s(a))
    \qquad\text{and}\qquad
    \gamma_s(k_X(x)) = k_X(\beta_s(x))
  \]
  for all $s \in G$, $a \in A$ and $x \in X$.
\end{prop}
Given a group action on a $C^*$-correspondence, we obtain two $C^*$-algebras: the crossed product $\mathcal{O}_X\rtimes_\gamma G$ of the Cuntz--Pimsner algebra $\mathcal{O}_X$, and the Cuntz--Pimsner algebra $\mathcal{O}_{X\rtimes_\beta G}$ of the crossed product correspondence. Hao and Ng showed that, for amenable groups, these two constructions agree, so that taking crossed products commutes with taking Cuntz--Pimsner algebras.
\begin{theorem}\cite[Theorem 2.10]{hao_ng_iso}\label{thm_HN}
  Let $(\beta, \alpha)$ be an action of an amenable locally compact group $G$ on a $C^*$-correspondence $X$ over $A$, and let $\gamma$ be the action of \autoref{prop_hao_ng_induced_action}. Then
  \[
    \mathcal{O}_X \rtimes_\gamma G\cong \mathcal{O}_{X\rtimes_\beta G}.
  \]
\end{theorem}
This isomorphism is now commonly referred to as the Hao--Ng isomorphism. Deaconu and Huang extended the crossed product construction and the Hao--Ng isomorphism to product systems. We now recall their construction and results.
\subsection{Group actions on product systems}
The following definitions about group actions on product systems are taken from \cite{deaconu_huang}.
\begin{definition}\label{def_action_product_system}
  An action $\beta$ of a locally compact group $G$ on a product system $X$ over $P$ is a family $\beta=(\beta^p)_{p\in P}$ such that $(\beta^p, \beta^e)$ is a continuous action of $G$ on $X_p$ for each $p \in  P$, and furthermore, for all $s \in  G$, for all $\zeta \in  X_p$, for all $\eta \in  X_q$: 
  $$\beta^{pq}_s(\zeta\eta) = \beta^p_s(\zeta)\beta^q_s(\eta).$$
\end{definition}

Given such an action, each fibre $X_p$ has a crossed product $X_p\rtimes_{\beta^p}G$ over the common coefficient algebra $A\rtimes_\alpha G$. To obtain a product system, one needs a multiplication between these fibres. It is given by a twisted convolution.
\begin{definition}\label{huang_multiplication}
  Let $\beta$ be an action of $G$ on a product system $X$ over $P$. The crossed product $X \rtimes_\beta G$ is the family $\bigsqcup_{p\in P} X_p \rtimes_{\beta^p} G$ of $C^*$-correspondences over $A \rtimes_{\beta^e} G$, with the multiplication defined for $\zeta \in C_c(G,X_p)$ and $\eta \in C_c(G,X_q)$ by
    \[
    (\zeta\eta)(s) = \int_G \zeta(t)\,\beta^q_t\big(\eta(t^{-1}s)\big)\,dt    \qquad (s\in G).
    \]
\end{definition}
\begin{rem}
  When $p=e$ (respectively $q=e$), the formula in \autoref{huang_multiplication} is exactly the left (respectively right) action of $A\rtimes_\alpha G$ on $X_q\rtimes_{\beta^q}G$ (respectively $X_p\rtimes_{\beta^p}G$) from \autoref{def_crossed_product_action_corres}. Thus, the multiplication extends the bimodule structure of the fibres.
\end{rem}
\begin{theorem}\cite[Proposition 3.4]{deaconu_huang}\label{thm_action_ps_essential}
  Let $\beta$ be an action of $G$ on a product system $X$ over $P$. Then, the crossed product $X \rtimes_\beta G$ is a product system over $P$ with coefficient algebra $A \rtimes_{\beta^e} G$.
  If $X$ is essential, then $X \rtimes_\beta G$ is also essential.
\end{theorem}
  As in the case of a single correspondence, the action passes to the Cuntz--Pimsner algebra, and for amenable groups there is a Hao--Ng isomorphism. Following \cite{deaconu_huang}, a product system $X$ is called row-finite if $\varphi_p(A)\subseteq\mathcal{K}(X_p)$ for all $p\in P$, and faithful if each left action $\varphi_p$ is injective.
\begin{theorem}\cite[Theorem 3.5]{deaconu_huang}\label{thm_hao_ng_action_ps_nk}
  Let $\beta$ be an action of $G$ on a row-finite and faithful product system $X$ over $P$. Then the action $\beta$ induces an action $\gamma$ of $G$ on the Cuntz--Pimsner algebra $\mathcal{O}_X$. Moreover, if G is amenable, then $X \rtimes_\beta G$ is row-finite and faithful, and for $P = \mathbb{N}^k$ and when $X$ is essential, we even have
  $$\mathcal{O}_X \rtimes_\gamma G \cong \mathcal{O}_{X \rtimes_\beta G}.$$
\end{theorem}
In \autoref{sec_hao_ng}, we show that the isomorphism in \autoref{thm_hao_ng_action_ps_nk} holds without the row-finiteness assumption and for arbitrary $P$, provided that $G$ is amenable and $X$ is faithful and essential; see \autoref{thm:DH-general}. The proof follows the same strategy as that of our Hao--Ng isomorphism for coactions.
\section{Coactions on correspondences and product systems}\label{sec_coactions}
In this section we recall coactions of locally compact groups on $C^*$-correspondences and their crossed products, and then introduce coactions on product systems. Our main result is that the crossed product of a product system by a coaction is again a product system
(\autoref{thm_crossedproduct_product_system}). When $G$ is abelian, it coincides with the crossed product by the dual group action. Throughout, $G$ is a locally compact group.
\subsection{Coactions on $C^{\ast}$-correspondences}
  Let $\delta_G\colon C^*(G)\to M(C^*(G)\otimes C^*(G))$ be the comultiplication, that is, the integrated form of $s\mapsto s\otimes s$, where we regard $G$ as a subset of $M(C^*(G))$. Recall that a coaction of $G$ on a $C^*$-algebra $A$ is an injective nondegenerate $*$-homomorphism $\delta\colon A\to M(A\otimes C^*(G))$ satisfying the coaction identity $\overline{\delta\otimes\mathrm{id}}\circ\delta=\overline{\mathrm{id}\otimes\delta_G}\circ\delta$ and the coaction-nondegeneracy condition $\overline{\operatorname{span}}\,\delta(A)(1\otimes C^*(G))=A\otimes C^*(G)$. 
  
  \begin{definition}\cite[Definition 2.10]{book_categorical}
    A coaction of a locally compact group $G$ on a $C^{\ast}$-correspondence $X$ is a nondegenerate correspondence homomorphism
    $$(\sigma,\delta):(X,A)\to (M(X\otimes C^*(G)), M(A\otimes C^*(G)))$$
    such that:
    \begin{enumerate}
      \item[(i)] $\delta$ is a coaction of $G$ on $A$;
      \item[(ii)] $\sigma$ satisfies the coaction identity given by the commutative diagram:
      \begin{equation*}
      \begin{split}
        \xymatrix{
        X\ar[rr]^{\sigma}\ar[d]^{\sigma} &&M(X\otimes C^*(G))\ar[d]^{\overline{\sigma\otimes \mathrm{id}}}\\
        M(X\otimes C^*(G))\ar[rr]^{\overline{\mathrm{id}\otimes \delta_G}}&&M(X\otimes C^*(G)\otimes C^*(G));
      } 
      \end{split}
      \end{equation*}
      \item[(iii)] $\sigma$ satisfies the non degeneracy condition of coactions, that is,
      $$\overline{\text{span}}\{(1\otimes C^*(G)).\sigma(X)\}=\overline{\text{span}}\{\sigma(X).(1\otimes C^*(G))\}=X\otimes C^*(G).$$
    \end{enumerate}
  \end{definition}
  The following definitions of covariant homomorphisms and crossed products of coactions are taken from \cite{coaction_quigg}. Let $w_G\in M(C_0(G)\otimes C^*(G))$ denote the unitary given by the canonical embedding $s\mapsto s$ of $G$ into $M(C^*(G))$, regarded as a strictly continuous function from $G$ to $M(C^*(G))$.
  \begin{definition}
    Let $\delta$ be a coaction of $G$ on $A$ and let $B$ be a $C^*$-algebra. A covariant homomorphism of a coaction $(A, \delta)$ in $M(B)$ is a pair $(\pi,\mu)$ of nondegenerate homomorphisms $\pi : A \to M(B)$ and $\mu : C_0(G) \to M(B)$ such that 
    $$\overline{\pi\otimes \mathrm{id}}\circ \delta(a)= \Ad \overline{\mu\otimes \mathrm{id}}(w_G)(\pi(a)\otimes 1)\qquad \text{for all }a \in A.$$   
  \end{definition}
  \begin{definition}
  Let $\delta$ be a coaction of $G$ on $A$. A crossed product of $(A,\delta)$ is a triple $(A\rtimes_\delta G, j_A, j_G)$, where $(j_A,j_G)$ is a covariant homomorphism of $(A,\delta)$ in $M(A\rtimes_\delta G)$ with the following universal property: for every covariant homomorphism $(\pi,\mu)$ of $(A,\delta)$ in $M(B)$, there is a unique nondegenerate homomorphism $\pi\rtimes\mu\colon A\rtimes_\delta G\to M(B)$ the following diagram commutes:
  \[
  \begin{tikzcd}[column sep=large, row sep=large]  A \arrow[r, "j_A"] \arrow[dr, "\pi"']    & M(A\rtimes_\delta G) \arrow[d, "\pi\rtimes\mu", "\exists!"']    & C_0(G) \arrow[l, "j_G"'] \arrow[dl, "\mu"] \\
  & M(B) &
  \end{tikzcd}.
  \]
\end{definition}
  \begin{rem}
    It follows that $A \rtimes_\delta G = \overline{\text{span}}\{j_A(a)j_G(f) : a \in A, f \in C_0(G)\}$. A concrete realisation is given by the regular representation
      \[
      \big(\overline{\mathrm{id}\otimes\lambda}\circ\delta,\ 1\otimes M\big)\colon (A,C_0(G))\longrightarrow M\big(A\otimes\mathcal K(L^2(G))\big),
      \]
    where $\lambda$ is the left regular representation of $G$ and $M\colon C_0(G)\to B(L^2(G))$ is the representation by multiplication operators.  We always realise $A\rtimes_\delta G$ inside $M(A\otimes\mathcal K(L^2(G)))$ in this way, so that $j_A=\overline{\mathrm{id}\otimes\lambda}\circ\delta$ and $j_G=1\otimes M$. Note that, unlike crossed products by actions, there is no distinction between full and reduced crossed products by a coaction: the regular representation is already universal.
  \end{rem}
  Coactions on correspondences have analogous notions of covariant representation and crossed product.
  \begin{definition}\label{covariant_rep_coaction}\cite[Definition 2.9]{coaction_quigg}
    Let $(\sigma, \delta)$ be a coaction of $G$ on a $C^{\ast}$-correspondence $X$ over $A$, and $B$ be a $C^{\ast}$-algebra. Let $(\psi, \pi) : (X, A) \to M(B)$ be a correspondence homomorphism, and let $\mu:C_0(G) \to M(B)$ be a $*$-homomorphisms. We say that $(\psi,\pi,\mu)$ is covariant for the coaction $(\sigma, \delta)$ if
    \begin{itemize}
      \item[(i)] $(\pi, \mu)$ is a covariant homomorphism for $(A,\delta)$;
      \item[(ii)] $\overline{\psi\otimes \mathrm{id}}(\sigma(x)) = \overline{\mu\otimes \mathrm{id}}(w_G)\cdot (\psi(x)\otimes 1)\cdot \overline{\mu\otimes \mathrm{id}}(w_G)^*$ for all $x \in X$.
    \end{itemize}
  \end{definition}
  \begin{definition}\cite[Proposition 3.9]{book_categorical}\label{def_crossed_product_correspondence}
    Let $(\sigma,\delta)$ be a coaction of $G$ on a $C^{\ast}$-correspondence $X$ over $A$, and put
    $$j_X=\overline{\mathrm{id}\otimes \lambda}\circ \sigma:X\to M(X\otimes \mathcal{K}(L^2(G))).$$
    The crossed product of $X$ by the coaction $(\sigma,\delta)$ is the closed subspace
    $$X\rtimes_\sigma G=\overline{\text{span}} \{j_X(x).j_G (f) : x \in X, f \in C_0(G)\}$$
    of $M(X\otimes \mathcal{K}(L^2(G)))$. With the operations of \autoref{iso_multiplier_adjointable}, $X\rtimes_\sigma G$ is a $C^{\ast}$-correspondence over $A\rtimes_\delta G$, and $(j_X,j_A)$ is a correspondence homomorphism.
  \end{definition}
  When $G$ is abelian, coactions of $G$ are equivalent to actions of the dual group $\widehat{G}$, and the crossed product by a coaction coincides with the crossed product by the corresponding action. 
  This is explained in \cite[Appendix A]{kim_coactions}.
\begin{prop}\cite[Proposition 3.1]{coaction_quigg}\label{prop_coaction_corres_extend}
  Let $(\sigma, \delta)$ be a coaction of $G$ on a correspondence $(X, A)$. If 
  $$\delta(I_X) \subset M(A \otimes C^*(G); I_X \otimes C^*(G)),$$
  then there is a unique coaction $\zeta$ of $G$ on $\mathcal{O}_X$ making the diagram 
  \[
  \xymatrix{
    (X,A)\ar[rr]^{(\sigma,\delta)\qquad\qquad\qquad}\ar[d]^{(k_X,k_A)}&& (M(X\otimes C^*(G)), M(A\otimes C^*(G)))\ar[d]^{(\overline{k_X\otimes id},\overline{k_A\otimes id})}\\
    \mathcal{O}_X\ar@{-->}[rr]^-{\zeta}_{\scriptstyle !\qquad\quad}&& M(\mathcal{O}_X\otimes C^*(G))
  }
  \]
  commute.
\end{prop}
\begin{theorem}\cite[Theorem 4.4]{coaction_quigg}
  Let $(\sigma, \delta)$ be a coaction of $G$ on a correspondence $(X, A)$ such that $\delta(I_X) \subset M(A \otimes C^*(G); I_X \otimes C^*(G))$, and let $\zeta$ be the associated coaction on $\mathcal{O}_X$, as in \autoref{prop_coaction_corres_extend}. If the canonical correspondence homomorphism
    $$(j_X, j_A) : (X, A)\to (M(X \rtimes_\sigma G), M(A \rtimes_\delta G))$$
is Cuntz--Pimsner covariant, then
$$\mathcal{O}_{X\rtimes_\sigma G} \cong \mathcal{O}_X \rtimes_\zeta G.$$
\end{theorem}
  \subsection{Coactions on product systems}
  A coaction of $G$ on a product system $X$ should consist of a coaction of $G$ on each fibre $X_p$, all restricting to the same coaction on the coefficient algebra $A=X_e$, which in addition respects the multiplication. This is exactly dual to \autoref{def_action_product_system}, where an action is a family $(\beta^p)$ of actions satisfying $\beta^{pq}_s(\zeta\eta)=\beta^p_s(\zeta)\beta^q_s(\eta)$.
\begin{definition}~\label{def_coaction_product}
     A coaction of $G$ on a product system $X$ over $P$ with coefficient algebra $A$ is a family $\sigma=(\sigma_p)_{p\in P}$ of maps $\sigma_p\colon X_p\to M(X_p\otimes C^*(G))$ such that
     \begin{enumerate}
      \item[(i)] $\delta=\sigma_e$ is a coaction of $G$ on $A$;
      \item[(ii)] for each $p\in P$, $(\sigma_p,\delta)$ is a coaction of $G$ on the correspondence $X_p$;
      \item[(iii)] $\sigma$ is multiplicative: in the sense that for all $p,q\in P$, the following diagram commutes:
      \begin{equation*}
      \begin{split} 
      \xymatrix{
        X_p\otimes_A X_q \ar[rr]^{\sigma_p\otimes \sigma_q\quad\quad\quad\quad\quad} \ar[d]^{\phi_{pq}} && M((X_p\otimes C^*(G))\otimes_{A\otimes C^*(G)} (X_q\otimes C^*(G)))\ar[d]^{M(\phi_{pq}\otimes \mathrm{id})}\\
        X_{pq}\ar[rr]^{\sigma_{pq}}&& M(X_{pq}\otimes C^*(G)).
      }
      \end{split}
      \end{equation*}
    \end{enumerate}
\end{definition}
  Observe that, in the \autoref{def_coaction_product} condition (iii) the horizontal map comes from the \autoref{inclusion_multiplier}, and the right vertical map extension of the isomorphism from $(X_p\otimes C^*(G))\otimes_{A\otimes C^*(G)}  (X_q\otimes C^*(G))$ to $X_{pq}\otimes C^*(G)$.
  \begin{prop}\label{rem_productsystem_action_coaction}
  Let $X$ be a product system over $P$ and let $G$ be a locally compact abelian
  group. For an action $\beta=(\beta^p)_{p\in P}$ of $\widehat G$ on $X$, define
  \[
    \sigma_p(x)(r)=\beta^p_r(x)\qquad (p\in P,\ x\in X_p,\ r\in\widehat G).
  \]
  Then $\sigma=(\sigma_p)_{p\in P}$ is a coaction of $G$ on $X$, and every
  coaction of $G$ on $X$ arises in this way from a unique action of
  $\widehat G$.
\end{prop}
\begin{proof}
  By \cite[Appendix A]{kim_coactions}, actions of $\widehat G$
  on each correspondence $X_p$, with the common action $\beta^e$ on $A$,
  correspond bijectively to coactions $(\sigma_p,\delta)$ of $G$ on $X_p$. It
  remains to show that, under this correspondence, condition (iii) of
  \autoref{def_coaction_product} is equivalent to multiplicativity of $\beta$.

  Under the identification $X_p\otimes C^*(G)\cong C_0(\widehat G,X_p)$, the
  multiplication of the product system $X\otimes C^*(G)$ from
  \autoref{ex_tensor_B} is the pointwise product
  $(fg)(r)=f(r)g(r)$. By strict continuity, the same holds for the product of
  \autoref{rem_mult_multipliers} on bounded continuous functions. Hence, for
  $x\in X_p$, $y\in X_q$ and $r\in\widehat G$,
  \[
    \big(\sigma_p(x)\sigma_q(y)\big)(r)=\beta^p_r(x)\,\beta^q_r(y)
    \qquad\text{and}\qquad
    \sigma_{pq}(xy)(r)=\beta^{pq}_r(xy).
  \]
  So $\sigma_{pq}(xy)=\sigma_p(x)\sigma_q(y)$ for all $x,y$ if and only if
  $\beta^{pq}_r(xy)=\beta^p_r(x)\beta^q_r(y)$ for all $x,y$ and $r$.
\end{proof}
  \begin{definition}\label{def_covariant_ps}
    Let $\sigma$ be a coaction of $G$ on a product system $X$ over $P$ and let $B$ be a $C^*$-algebra. Let $\psi=(\psi_p)_{p\in P}$ be a family such that each $(\psi_p,\psi_e)\colon (X_p,A)\to M(B)$ is a correspondence homomorphism, and let $\mu\colon C_0(G) \to M(B)$ be a nondegenerate $*$-homomorphism. We say that $(\psi, \mu)$ is \emph{covariant} for $\sigma$ if
  \begin{enumerate}
    \item[(i)] $\psi$ is multiplicative, that is, $\psi_{pq}(xy)=\psi_p(x)\psi_q(y)$ for all $x\in X_p$ and $y\in X_q$, and
    \item[(ii)] for each $p\in P$, $(\psi_p,\psi_e,\mu)$ is covariant for the coaction $(\sigma_p,\delta)$ in the sense of \autoref{covariant_rep_coaction}.
  \end{enumerate}
  \end{definition} 
  \begin{definition}\label{def_crossed_product_ps}
    Let $\sigma$ be a coaction of $G$ on a product system $X$ over $P$. For $p\in P$ let $j_{X_p}:=\overline{\mathrm{id}_{X_p}\otimes \lambda}\circ \sigma_p$, as in \autoref{def_crossed_product_correspondence}. The \emph{crossed product} of $X$ by $\sigma$ is the family
  \[
    X\rtimes_\sigma G=\bigsqcup_{p\in P}X_p\rtimes_{\sigma_p} G,
    \qquad
    X_p\rtimes_{\sigma_p} G=\overline{\operatorname{span}}\{j_{X_p}(x)\cdot j_G(f):x\in X_p,\ f\in C_0(G)\},
  \]
  of $C^*$-correspondences over $A\rtimes_{\delta} G$, where $\delta=\sigma_e$. Note that $j_{X_e}=j_A$, so the fibre over $e$ is $A\rtimes_{\delta} G$.
  \end{definition}
  To show that $X\rtimes_\sigma G$ is a product system over $P$, we must multiply elements of different fibres. Since $X_p\rtimes_{\sigma_p}G$ sits inside $M(X_p\otimes\mathcal{K}(L^2(G)))$, which by \autoref{iso_multiplier_adjointable} is a space of adjointable operators, we multiply by composing operators. For this we need the following canonical isomorphisms.

  For $p,q\in P$, the multiplication of $X$ induces a unitary (an isomorphism of
right Hilbert $A$-modules)
\begin{equation*}
  \rho_{p,q}\colon(X_p\otimes \H)\otimes_A X_q  \longrightarrow  X_{pq}\otimes \H,
  \qquad
  \rho_{p,q}\big((x\otimes \xi)\otimes y\big)=xy\otimes \xi,
\end{equation*}
for $x\in X_p$, $y\in X_q$ and $\xi\in \H$. Indeed,
\[
  \big\langle (x\otimes \xi)\otimes y,(x'\otimes \xi')\otimes y'\big\rangle
  =\langle \xi,\xi'\rangle\,\langle y,\varphi_q(\langle x,x'\rangle)y'\rangle
  =\langle \xi,\xi'\rangle\,\langle xy,x'y'\rangle,
\]
so $\rho_{p,q}$ is isometric, and its range is dense because the products $xy$
span a dense subspace of $X_{pq}$. For $p=e$ this reads
$\rho_{e,q}((a\otimes \xi)\otimes y)=\varphi_q(a)y\otimes \xi$, and $\rho_{e,q}$
is surjective because $X_q$ is essential. 

  \begin{lemma}\label{lem_multiplication}
  For $p,q\in P$ and $T\in \mathcal{L}_A(A\otimes \H, X_p\otimes \H)$, define
  \[
    \widehat{T}_q:= \rho_{p,q}\circ(T\otimes\mathrm{id}_{X_q})\circ \rho_{e,q}^{-1}
    \colon X_q\otimes \H \to X_{pq}\otimes \H.
  \]
  And for $S\in \mathcal{L}_A(A\otimes \H, X_q\otimes \H)$, define
  \[
    T\cdot S:=\widehat{T}_q\circ S\in\mathcal{L}_A(A\otimes \H, X_{pq}\otimes \H).
  \]
  This product is bilinear and satisfies $\|T\cdot S\|\leq\|T\|\,\|S\|$. 
\end{lemma}
\begin{proof}
  For adjointable $T$, the operator $T\otimes\mathrm{id}_{X_q}$ is well-defined and adjointable with $\|T\otimes\mathrm{id}_{X_q}\|\leq\|T\|$. Since $\rho_{p,q}$ and $\rho_{e,q}$ are unitaries, $\widehat T_q$ is adjointable with $\|\widehat T_q\|\leq\|T\|$, and the remaining assertions follow.
\end{proof}
  To show that this product makes $X\rtimes_\sigma G$ into a product system, we need to know how the operation $T\mapsto\widehat{T}_q$ interacts with composition, with adjoints and with the coefficient algebra. The next lemma collects the facts we use repeatedly.
    \begin{lemma}\label{lem_miscellaneous}
       Let $X$ be a product system over $P$, let $p,q\in P$, and let $\H$ be a Hilbert space.
  \begin{enumerate}
    \item For every $m\in \mathcal{L}_A(A\otimes \H)\cong M(A\otimes \mathcal{K}(\H))$, we have $\widehat{m}_q=\overline{\varphi_q\otimes\mathrm{id}}(m)$.
    \item For all $T\in \mathcal{L}_A(A\otimes \H, X_p\otimes \H)$ and $m\in \mathcal{L}_A(A\otimes \H)$, we have $\widehat{(T\circ m)}_q=\widehat{T}_q\circ \widehat{m}_q$. 
    \item Let $x\in X_p$ and $b\in B(\H)$, and let $T\in \mathcal{L}_A(A\otimes \H,X_p\otimes \H)$ be the operator $a\otimes\xi\mapsto x a\otimes b\xi$. Then
      \[
        \widehat T_q(y \otimes\eta)=xy\otimes b\eta \qquad(y\in X_q,\ \eta\in \H).
      \]
    \item For all $T,T'\in \mathcal{L}_A(A\otimes \H, X_p\otimes \H)$, we have
      $(\widehat{T}_q)^*\,\widehat{T'}_q=\overline{\varphi_q\otimes\mathrm{id}}(T^*T')$.
      \item For all $T,T'\in \mathcal{L}_A(A\otimes \H, X_p\otimes \H)$ and $S,S'\in \mathcal{L}_A(A\otimes \H, X_q\otimes \H)$, we have
      $$\langle T\cdot S,\ T'\cdot S'\rangle=\langle S,\ \langle T,T'\rangle\cdot S'\rangle.$$
  \end{enumerate}
    \end{lemma}
    \begin{proof}
      ~\begin{enumerate}
        \item  First let $m = a \otimes k$ with $a\in A$ and $k\in \mathcal{K}(\H)$, so that $m(b\otimes\xi)=ab\otimes k\xi$. For $b \in A$, $\eta \in \H$ and $y \in X_q$ we have
        \begin{equation*}
        \begin{split}
          \rho_{e,q} \circ (m \otimes \mathrm{id}_{X_q})\big((b \otimes \eta) \otimes y\big)
          &= \rho_{e,q}\big((ab \otimes k\eta) \otimes y\big)\\
          &= \varphi_q(ab) y \otimes k\eta \\
          &= (\varphi_q(a) \otimes k)\big(\varphi_q(b)y \otimes \eta\big)\\
          &= (\varphi_q \otimes \mathrm{id})(m)\, \rho_{e,q}\big((b \otimes \eta) \otimes y\big).      
        \end{split}
        \end{equation*}
        By linearity and continuity, for all $m \in A \otimes \mathcal{K}(\H)$ we have
           $$\rho_{e,q}\,(m \otimes \mathrm{id}_{X_q})=(\varphi_q \otimes \mathrm{id})(m)\,\rho_{e,q}.$$
  Now let $m \in \mathcal{L}_A(A\otimes \H)$. For
  $c \in A \otimes \mathcal{K}(\H)$ and $\xi \in X_q \otimes \H$, we obtain
      \begin{align*}
      \widehat{m}_q\big((\varphi_q \otimes \mathrm{id})(c)\,\xi\big)
        &= \rho_{e,q}\left(m \otimes \mathrm{id}_{X_q}\right) \circ
          \rho_{e,q}^{-1}\,(\varphi_q \otimes \mathrm{id})(c)\,\xi \\
        &= \rho_{e,q}\left(m \otimes \mathrm{id}_{X_q}\right) \circ
          \left(c \otimes \mathrm{id}_{X_q}\right) \circ \rho_{e,q}^{-1}\,\xi \\
        &= \rho_{e,q}\left(mc \otimes \mathrm{id}_{X_q}\right) \circ \rho_{e,q}^{-1}\,\xi \\
        &= (\varphi_q \otimes \mathrm{id})(mc)\,\xi \\
        &= \overline{\varphi_q \otimes \mathrm{id}}\,(m)\big((\varphi_q \otimes \mathrm{id})(c)\,\xi\big).
    \end{align*}
    Since, $\varphi_q\otimes \mathrm{id}$ is non-degenerate, we have $\widehat{m}_q = \overline{\varphi_q \otimes \mathrm{id}}\,(m)$ for all $m \in M(A \otimes \mathcal{K}(\H))$.
    \item Since $(T\circ m)\otimes \mathrm{id}_{X_q}=(T\otimes \mathrm{id}_{X_q})\circ(m\otimes \mathrm{id}_{X_q})$,
      \[
        \widehat{(T\circ m)}_q
        =\rho_{p,q}(T\otimes \mathrm{id}_{X_q})\rho_{e,q}^{-1}\circ\rho_{e,q}(m\otimes \mathrm{id}_{X_q})\rho_{e,q}^{-1}
        =\widehat{T}_q\circ \widehat{m}_q.
      \]
    \item For $a\in A$, $z\in X_q$ and $\eta\in \H$ we have
      $\rho_{e,q}^{-1}\big(\varphi_q(a)z\otimes\eta\big)=(a\otimes\eta)\otimes z$. Then
      \begin{equation*}
      \begin{split}
        \widehat T_q\big(\varphi_q(a)z\otimes\eta\big)&=\rho_{p,q} (T\otimes \mathrm{id}_{X_q})\rho_{e,q}^{-1}\big(\varphi_q(a)z\otimes\eta\big)\\
        &=\rho_{p,q} (T\otimes \mathrm{id}_{X_q})\big((a\otimes\eta)\otimes z\big)\\
        &=\rho_{p,q} \big(T(a\otimes\eta)\otimes z\big)\\
        &=\rho_{p,q} \big((xa\otimes b\eta)\otimes z\big)\\
        &=x(\varphi_q(a).z)\otimes b\eta.
      \end{split}
      \end{equation*}
      Since, the elementary tensors $\varphi_q(a)z\otimes\eta$ span a dense subspace of $X_q\otimes \H$, and both operators are bounded, we have $\widehat T_q(y\otimes\eta)=xy\otimes b\eta$ for all $y\in X_q$ and $\eta\in \H$.
      \item Since $\rho_{p,q}$ and $\rho_{e,q}$ are unitaries and $(T\otimes\mathrm{id}_{X_q})^*=T^*\otimes\mathrm{id}_{X_q}$, we get
      \begin{equation*}
      \begin{split}
        (\widehat{T}_q)^*\,\widehat{T'}_q&=\rho_{e,q}(T^*\otimes\mathrm{id}_{X_q})\rho_{p,q}^{-1}\rho_{p,q}(T'\otimes\mathrm{id}_{X_q})\rho_{e,q}^{-1}\\
        &=\rho_{e,q}(T^*T'\otimes\mathrm{id}_{X_q})\rho_{e,q}^{-1}\\
        &=\widehat{(T^*T')}_q\\
        &=\overline{\varphi_q\otimes\mathrm{id}}(T^*T')\qquad\text{by part (1).}
      \end{split}
      \end{equation*}
      \item From part (4) we have,
        \[
          \langle T\cdot S, T'\cdot S'\rangle=S^*(\widehat{T}_q)^*\widehat{T'}_qS'
          =S^*\,\overline{\varphi_q\otimes\mathrm{id}}(T^*T')\,S'
          =\langle S,\langle T,T'\rangle\cdot S'\rangle.
        \]
      \end{enumerate}      
    \end{proof}
    \begin{rem}
      ~\begin{enumerate}
        \item Since, $\mathcal{L}_A(A\otimes \H, X\otimes \H)\cong M(X\otimes \mathcal{K}(\H))$, from \autoref{lem_multiplication} we get the multiplication map from $M(X_p\otimes\mathcal{K}(\H))$ and $M(X_q\otimes\mathcal{K}(\H))$ to $M(X_{pq}\otimes\mathcal{K}(\H))$. Moreover, by \autoref{lem_miscellaneous}(5) the map $T\otimes S\mapsto T\cdot S$ extends to an isometric bimodule map from $M(X_p\otimes\mathcal{K}(\H))\otimes_{M(A\otimes\mathcal{K}(\H))}M(X_q\otimes\mathcal{K}(\H))$ to $M(X_{pq}\otimes\mathcal{K}(\H))$.
        \item When $p=e$ or $q=e$, the product of \autoref{lem_multiplication} reduces to the module actions. By \autoref{lem_miscellaneous}(1), $m\cdot S=\overline{\varphi_q\otimes\mathrm{id}}(m)\circ S$ for $m\in M(A\otimes\mathcal{K}(\H))$; and since $\rho_{p,e}$ is the canonical isomorphism $(X_p\otimes\H)\otimes_A A\cong X_p\otimes\H$, we have $\widehat T_e=T$ and hence $T\cdot m=T\circ m$. Thus, the multiplication extends the $A\rtimes_\delta G$-bimodule structure of each $X_p\rtimes_{\sigma_p}G$.
      \end{enumerate}
    \end{rem}
The next lemma shows that the multiplication defined above is associative.
  \begin{lemma}\label{lem_associative}
    Let $T\in M(X_p\otimes \mathcal{K}(L^2(G)))$, $S\in M(X_q\otimes \mathcal{K}(L^2(G)))$ and $R\in M(X_r\otimes \mathcal{K}(L^2(G)))$. Then $(T\cdot S)\cdot R=T\cdot(S\cdot R)$. 
    \end{lemma}
  \begin{proof}
    By definition, $(T\cdot S).R=\widehat{(T\cdot S)}_r\circ R$ and $T.(S\cdot R)=\widehat{T}_{qr}\circ \widehat{S}_r\circ R$. Hence, it is enough to show that $\widehat{(T\cdot S)}_r=\widehat{T}_{qr}\circ \widehat{S}_r$.

    Let $a\otimes \eta\in A\otimes L^2(G)$, and $y\in X_q$, then $\rho_{e,q}(a\otimes \eta\otimes y)=a.y\otimes \eta$. Since finite sums of elementary tensors are dense in $X_p\otimes L^2(G)$ and all the maps involved are bounded and linear, it suffices to consider the case $T(a\otimes \eta)=\sum_i x_i\otimes \eta_i$, a finite sum with $x_i\in X_p$ and $\eta_i\in L^2(G)$. Hence, we have
    $$\widehat{T}_q(a.y\otimes \eta)=\rho_{p,q}(T(a\otimes \eta)\otimes y)=\rho_{p,q}(\sum_i (x_i\otimes \eta_i) \otimes y)=\sum_i x_i.y\otimes \eta_i.$$

    Let $a\in A$, $y\in X_q$, $z\in X_r$ and $\eta\in L^2(G)$, then we have $\rho_{e,qr}(a\otimes \eta\otimes y.z)=a.y.z\otimes \eta$. Hence, we have
    \begin{equation*}
    \begin{split}
      \widehat{T}_{qr}(a.y.z\otimes \eta)&=\rho_{p,qr}(T(a\otimes \eta)\otimes y.z)=\rho_{p,qr}(\sum_i (x_i\otimes \eta_i) \otimes y.z)\\
      &=\sum_i x_i.y.z\otimes \eta_i=\rho_{pq,r}(\sum_i (x_i.y\otimes \eta_i) \otimes z)\\
      &=\rho_{pq,r}(\widehat{T}_q(a.y\otimes \eta) \otimes z).
    \end{split}
    \end{equation*}
    Therefore, we get $\widehat{T}_{qr}\circ\rho_{q,r}=\rho_{pq,r}\circ\big(\widehat{T}_q\otimes\mathrm{id}_{X_r}\big).$ Hence, we have
    \begin{equation*}
    \begin{split}
      \widehat{(T\cdot S)}_r&=\rho_{pq,r}\big((\widehat{T}_q\circ S)\otimes\mathrm{id}_{X_r}\big)\rho_{e,r}^{-1}\\
    &=\rho_{pq,r}\big(\widehat{T}_q\otimes\mathrm{id}_{X_r}\big)(S\otimes\mathrm{id}_{X_r})\rho_{e,r}^{-1}\\
    &=\widehat{T}_{qr}\circ\rho_{q,r}(S\otimes\mathrm{id}_{X_r})\rho_{e,r}^{-1}\\
    &=\widehat{T}_{qr}\circ\widehat{S}_r.
    \end{split}
    \end{equation*}

    Therefore, we have $\widehat{(T\cdot S)}_r=\widehat{T}_{qr}\circ \widehat{S}_r$. Hence, the multiplication is associative.
  \end{proof}

For a single correspondence $X$, the canonical maps $(j_{X}, j_{A})$ into the crossed product are well--behaved with
respect to Cuntz--Pimsner covariance: by \cite[Corollary 4.6]{coaction_quigg}, if $\sigma$ is a
coaction of $G$ on a correspondence $(X,A)$ and either $G$ is amenable or the left action
is faithful, then the canonical correspondence homomorphism
\[
(j_X,j_A)\colon(X,A)\to\big(M(X\rtimes_\sigma G),\,M(A\rtimes_\delta G)\big)
\]
is Cuntz--Pimsner covariant. Since the fibres of our product systems are faithful, this applies to
every fibre $X_p$, with no amenability assumption on $G$. The new point for product systems is
that the maps $j_{X_p}$ are compatible with the multiplication.
\begin{lemma}\label{lem_j_multiplicative}
  Let $\sigma$ be a coaction of $G$ on a product system $X$ over $P$. Then $j_{X_p}(x)\cdot j_{X_q}(y)=j_{X_{pq}}(xy)$ for all $x\in X_p$ and $y\in X_q$. Moreover, for each $p\in P$, the map $j_{X_p}$ is Cuntz--Pimsner covariant representation by \cite[Corollary 4.6]{coaction_quigg}.
\end{lemma}

\begin{proof}
  Write $\H=L^2(G)$. We first treat elements of $X_p\otimes C^*(G)$ and
  $X_q\otimes C^*(G)$. For $x\in X_p$, $y\in X_q$, $f,g\in C^*(G)$, $a\in A$
  and $\xi\in\H$, by \autoref{lem_miscellaneous}(3) we get,
  \begin{equation*}
  \begin{split}
    \big((\mathrm{id}\otimes\lambda)(x\otimes f)\cdot(\mathrm{id}\otimes\lambda)(y\otimes g)\big)(a\otimes\xi)&=\widehat{(x\otimes \lambda(f))}_q\circ (y\otimes \lambda(g))(a\otimes\xi)\\
    &=xya\otimes\lambda(fg)\xi.
  \end{split}
  \end{equation*}
  Therefore, for $x\in X_p$, $y\in X_q$ and $f,g\in C^*(G)$ we have $(\mathrm{id}\otimes\lambda)(x\otimes f)\cdot(\mathrm{id}\otimes\lambda)(y\otimes g)
  =(\mathrm{id}\otimes\lambda)\big((x\otimes f)(y\otimes g)\big)$. By
  linearity and density of the span of elementary tensors in $X_p\otimes C^*(G)$ and $X_q\otimes C^*(G)$, for all $u\in X_p\otimes C^*(G)$ and $w\in X_q\otimes C^*(G)$ we have
  $$(\mathrm{id}\otimes\lambda)(u)\cdot(\mathrm{id}\otimes\lambda)(w)=(\mathrm{id}\otimes\lambda)(uw).$$
  Now fix $x\in X_p$, $y\in X_q$ and $b\in A\otimes C^*(G)$. Since
  $\sigma_q(y)b\in X_q\otimes C^*(G)$ and $X_q\otimes C^*(G)$ is essential, the
  Cohen--Hewitt factorization theorem gives $c\in A\otimes C^*(G)$ and
  $w\in X_q\otimes C^*(G)$ with $\sigma_q(y)b=c\cdot w$. By construction of
  the product in \autoref{rem_mult_multipliers} (see
  \autoref{thm_map_tensor_extend}), we have
  $(\sigma_p(x)\sigma_q(y))b=(\sigma_p(x)c)\,w$, where
  $\sigma_p(x)c\in X_p\otimes C^*(G)$. Using in turn the definition of $j$,
  the compatibility of $\overline{\mathrm{id}\otimes\lambda}$ with the module
  actions, from \autoref{lem_miscellaneous}(1), (2) and
  condition (iii) of \autoref{def_coaction_product}, we compute
  \begin{align*}
    \big(j_{X_p}(x)\cdot j_{X_q}(y)\big)(\mathrm{id}_A\otimes\lambda)(b)  &=\widehat{j_{X_p}(x)}_q\circ (\overline{\mathrm{id}\otimes\lambda}\circ\sigma_q(y))(\mathrm{id}_A\otimes\lambda)(b)\\
    &=\widehat{j_{X_p}(x)}_q\,(\mathrm{id}\otimes\lambda)(c\cdot w)\\
    &=\widehat{j_{X_p}(x)}_q\;\overline{\varphi_q\otimes\mathrm{id}}\big((\mathrm{id}_A\otimes\lambda)(c)\big)\,(\mathrm{id}\otimes\lambda)(w).
  \end{align*}
  By \autoref{lem_miscellaneous}(1), (2), we have $\widehat{j_{X_p}(x)}_q\;\overline{\varphi_q\otimes\mathrm{id}}\big((\mathrm{id}_A\otimes\lambda)(c)\big)=\widehat{\big(j_{X_p}(x)\circ(\mathrm{id}_A\otimes\lambda)(c)\big)}_q.$ Therefore, we have
  \begin{equation*}
  \begin{split}
    \big(j_{X_p}(x)\cdot j_{X_q}(y)\big)(\mathrm{id}_A\otimes\lambda)(b)  &=\widehat{\big(j_{X_p}(x)\circ(\mathrm{id}_A\otimes\lambda)(c)\big)}_q\,(\mathrm{id}\otimes\lambda)(w)\\
    &=(\mathrm{id}\otimes\lambda)\big(\sigma_p(x)c\big)\cdot(\mathrm{id}\otimes\lambda)(w)\\
    &=(\mathrm{id}\otimes\lambda)\big((\sigma_p(x)c)\,w\big)
     =(\mathrm{id}\otimes\lambda)\big(\sigma_{pq}(xy)\,b\big)\\
    &=j_{X_{pq}}(xy)\,(\mathrm{id}_A\otimes\lambda)(b).
  \end{split}
  \end{equation*}

  Since $\mathrm{id}_A\otimes\lambda$ is nondegenerate, the vectors
  $(\mathrm{id}_A\otimes\lambda)(b)\zeta$ with $b\in A\otimes C^*(G)$ and
  $\zeta\in A\otimes\H$ span a dense subspace of $A\otimes\H$. Hence
  $j_{X_p}(x)\cdot j_{X_q}(y)=j_{X_{pq}}(xy)$.
\end{proof}
\begin{lemma}\cite[Theorem 4.3]{kim_coactions}\label{lem_essential}
  For each $p\in P$, the correspondence $X_p\rtimes_{\sigma_p}G$ over $A\rtimes_\delta G$ is essential. Consequently, its left action extends to $M(A\rtimes_\delta G)$; in particular, $\overline{\varphi_p\otimes\mathrm{id}}(j_G(f))\circ S\in X_p\rtimes_{\sigma_p}G$ for all $f\in C_0(G)$ and $S\in X_p\rtimes_{\sigma_p}G$.
\end{lemma}
  Now we are ready to prove that the crossed product of a product system by a coaction is again a product system.
  \begin{theorem}\label{thm_crossedproduct_product_system}
    Let $\sigma$ be a coaction of a locally compact group $G$ on a product system $X$ over $P$. With the multiplication of \autoref{lem_multiplication}, the crossed product $X\rtimes_\sigma G$ is a product system over $P$ with coefficient algebra $A\rtimes_\delta G$.
  \end{theorem}
  \begin{proof}
    First, we will prove the well-definedness of the multiplication map. Let $T\in X_p\rtimes_{\sigma_p} G$ and $S\in X_q\rtimes_{\sigma_q} G$. Without loss of generality, take $T=j_{X_p}(x)\circ j_G(f)$ and $S=j_{X_q}(y)\circ j_G(g)$ for some $x\in X_p$, $y\in X_q$, and $f, g\in C_0(G)$.
    \begin{equation*}
    \begin{split}
      T.S =\widehat{(j_{X_p}\circ j_G(f))} \circ (j_{X_q}(y)\circ j_G(g))= (\widehat{(j_{X_p}(x))}_q\circ \widehat{(j_G(f))}_q)\circ (j_{X_q}(y)\circ j_G(g)).
    \end{split}
    \end{equation*}
    From \autoref{lem_miscellaneous}(2), we have $\widehat{(j_G(f))}_q=\overline{(\varphi_q\otimes \mathrm{id})}(j_G(f))$. Hence, we have
    \begin{equation*}
    \begin{split}
      T.S &= (\widehat{(j_{X_p}(x))}_q\circ (\overline{(\varphi_q\otimes \mathrm{id})}(j_G(f))))\circ (j_{X_q}(y)\circ j_G(g))\\
      &= (\widehat{(j_{X_p}(x))}_q\circ (\overline{(\varphi_q\otimes \mathrm{id})}(j_G(f))\circ j_{X_q}(y)))\circ j_G(g)\\
      &= (\widehat{(j_{X_p}(x))}_q\circ (j_G(f)\cdot j_{X_q}(y)))\circ j_G(g)\\
      &= \widehat{(j_{X_p}(x))}_q\circ (\lim_i \sum_i (j_{X_q}(y_i)\circ j_G(f_i)))\circ j_G(g)\\
      &= \widehat{(j_{X_p}(x))}_q\circ (\lim_i \sum_i (j_{X_q}(y_i)\circ j_G(f_ig)))\\
      &= \lim_i \sum_i (j_{X_{pq}}(xy_i)\circ j_G(f_ig)).
    \end{split}
    \end{equation*}
    Since the elements $T$ of this form span a dense subspace of $X_p\rtimes_{\sigma_p}G$, \autoref{lem_multiplication} shows that $(X_p\rtimes_{\sigma_p}G)\otimes (X_q\rtimes_{\sigma_q}G)\subseteq X_{pq}\rtimes_{\sigma_{pq}}G$, which is clearly surjecitve. And, since $M(X_p\otimes \mathcal{K}(L^2(G)))\otimes M(X_q\otimes \mathcal{K}(L^2(G)))$ isometrically embeds into $M(X_{pq}\otimes \mathcal{K}(L^2(G)))$, which shows that the multiplication is injective. Hence, we get $C^{\ast}$-correspondence isomorphism between $(X_p\rtimes_{\sigma_p} G) \otimes (X_q\rtimes_{\sigma_q} G)$ and $X_{pq}\rtimes_{\sigma_{pq}} G$. The multiplication is associativity follows from ~\autoref{lem_associative}. Hence, we conclude that the crossed product $X\rtimes_\sigma G$ is a product system over $P$ with coefficient algebra $A\rtimes_\delta G$.
  \end{proof}
  When $G$ is abelian, \autoref{rem_productsystem_action_coaction} shows that coactions of $G$ on $X$ are the same as actions of the dual group $\widehat G$. A single symmetry of $X$ therefore gives rise to two crossed products: the crossed product $X\rtimes_\beta\widehat G$ of Deaconu and Huang (\autoref{huang_multiplication}), and the crossed product $X\rtimes_\sigma G$ of \autoref{def_crossed_product_ps}. Our next result shows that they coincide, so the construction of \autoref{thm_crossedproduct_product_system} is consistent with \cite{deaconu_huang}. For a single correspondence this is \cite[Corollary~B.7]{kim_coactions}; the new point is that the fibrewise isomorphisms respect the multiplication.

  \begin{theorem}\label{thm_crossed_product_abelian_ps}
    Let $X$ be a product system over $P$, let $G$ be a locally compact abelian group, let $\beta=(\beta^p)_{p\in P}$ be an action of $\widehat{G}$ on $X$, and let $\sigma$ be the corresponding coaction of $G$ on $X$ (\autoref{rem_productsystem_action_coaction}). Then
        \[
          X\rtimes_\beta \widehat{G}\cong X\rtimes_\sigma G
        \]
  as product systems over $P$.
  \end{theorem}
  \begin{proof}
    For $x\in X_p$ and $f\in C_c(\widehat G)$, we write $x\otimes f$ for the function $s\mapsto f(s)x$ in $C_c(\widehat G,X_p)$; these functions span a dense subspace of $X_p\rtimes_{\beta^p}\widehat G$. By \cite[Corollary~B.7]{kim_coactions}, for each $p\in P$ there is an isomorphism of $C^*$-correspondences
  \[
    \psi_{\beta^p}\colon X_p\rtimes_{\beta^p} \widehat{G}\longrightarrow X_p\rtimes_{\sigma_p} G,
    \qquad \psi_{\beta^p}(x\otimes f)=j_{X_p}(x)\, j_G(\widehat{f}),
  \]
  compatible with the isomorphism $\psi_e\colon A\rtimes_\alpha\widehat G\to A\rtimes_\delta G$ of coefficient algebras. Concretely, regarding $C_c(\widehat G,A)$ as a dense subspace of
  $A\otimes L^2(\widehat G)$, we have, for $\xi\in C_c(\widehat{G},X_p)$, $h\in C_c(\widehat{G},A)$ and $r\in \widehat{G}$,
  \[
    (\psi_{\beta^p}(\xi)h)(r)=\int_{\widehat{G}} (\beta^p)_{r^{-1}}(\xi(s)).h(s^{-1}r)ds,\qquad
      (\pi_{\beta^e}(f)h)(r)=\int_{\widehat{G}} (\beta^e)_{r^{-1}}(f(s)).h(s^{-1}r)ds.
  \]
  Here $\psi_{\beta^p}(\xi)$ is an operator from $A\otimes L^2(\widehat G)$ to $X_p\otimes L^2(\widehat G)$. We identify it with an element of $M(X_p\otimes \mathcal{K}(L^2(G)))$ by conjugating with $1\otimes F$, where $F\colon L^2(\widehat G)\to L^2(G)$ is the Plancherel unitary \cite{kim_coactions}. Since $\rho_{p,q}\circ\big((1\otimes F)\otimes\mathrm{id}_{X_q}\big)=(1\otimes F)\circ\rho_{p,q}$, this conjugation commutes with the operation $T\mapsto\widehat T_q$. By \autoref{lem_multiplication}, valid for every Hilbert space, we may therefore compute products in $\mathcal{L}_A(A\otimes L^2(\widehat G),X_{pq}\otimes L^2(\widehat G))$.

  Since $\psi=(\psi_{\beta^p})_{p\in P}$ consists of correspondence isomorphisms with the common coefficient isomorphism $\psi_{\beta^e}$, it remains to show that $\psi$ is multiplicative. By bilinearity and continuity of both multiplications, it suffices to show that for $x\in X_p$, $y\in X_q$ and $f_1,f_2\in C_c(\widehat G)$
    \begin{equation*}
    \psi_{\beta^p}(x\otimes f_1)\cdot \psi_{\beta^q}(y\otimes f_2)=\psi_{\beta^{pq}}\big((x\otimes f_1)(y\otimes f_2)\big).
  \end{equation*}
  Let $T=\psi_{\beta^p}(x\otimes f_1)$ and $S=\psi_{\beta^q}(y\otimes f_2)$, we first compute $\widehat T_q$. For $h\in C_c(\widehat{G}, A)$ and $y'\in X_q$, the vector $\rho_{e,q}(h\otimes y')$ is the function $\chi\mapsto h(\chi)\cdot y'$, we have
  \begin{equation*}
  \begin{split}
    \big(\rho_{p,q}\circ(T\otimes \mathrm{id}_{X_{q}})(h\otimes y')\big)(\chi)
    &= (Th)(\chi)\cdot y'\\
    &= \beta^{p}_{\chi^{-1}}(x)\,\int_{\widehat{G}} f_1(\xi)\,h(\xi^{-1}\chi)\,d\xi\,y'\\
    &= \int_{\widehat{G}} f_1(\xi)\,\beta^{p}_{\chi^{-1}}(x)\,h(\xi^{-1}\chi)\,y'\,d\xi.
  \end{split}
  \end{equation*}
  Therefore, we get $(\widehat{T}_q g)(\chi) =\int_{\widehat{G}} f_1(\xi)\, \beta^{p}_{\chi^{-1}}(x)\, g(\xi^{-1}\chi)\,d\xi$ for all $g$ in the span of the functions $\chi\mapsto h(\chi)y'$, and by continuity for all $g\in C_c(\widehat G,X_q)$.

  Now let $h\in C_{c}(\widehat{G}, A)$ and $\chi \in \widehat{G}$. Since, $(Sh)(\eta')=\int_{\widehat G}f_2(\eta)\,\beta^q_{\eta'^{-1}}(y)\,h(\eta^{-1}\eta')\,d\eta$. We get,
  \begin{align*}
    \big((T\cdot S)h\big)(\chi)
    &= \int_{\widehat{G}} f_1(\xi)\, \beta^{p}_{\chi^{-1}}(x)\,(Sh)(\xi^{-1}\chi)\, d\xi \\
    &= \int_{\widehat{G}} \int_{\widehat{G}} f_1(\xi)f_2(\eta)\, \beta^{p}_{\chi^{-1}}(x)\, \beta^{q}_{\chi^{-1}\xi}(y)\, h(\eta^{-1}\xi^{-1}\chi)\, d\eta\, d\xi.
  \end{align*}
  Substituting $\zeta=\xi\eta$ in the inner integral (left invariance of Haar measure), and using $\beta^q_{\chi^{-1}\xi}=\beta^q_{\chi^{-1}}\beta^q_\xi$ and the multiplicativity of $\beta$, we get
  \begin{align*}
    \big((T\cdot S)h\big)(\chi)
    &= \int_{\widehat{G}} \int_{\widehat{G}} f_1(\xi) f_2(\xi^{-1}\zeta)\, \beta^{p}_{\chi^{-1}}(x)\,\beta^{q}_{\chi^{-1}}\big(\beta^{q}_{\xi}(y)\big)\, h(\zeta^{-1}\chi)\, d\zeta\, d\xi \\
    &= \int_{\widehat{G}} \int_{\widehat{G}} f_1(\xi) f_2(\xi^{-1}\zeta)\, \beta^{pq}_{\chi^{-1}}\big(x\, \beta^{q}_{\xi}(y)\big)\, h(\zeta^{-1}\chi)\, d\zeta\, d\xi.
  \end{align*}
  On the other hand, by \autoref{huang_multiplication},
$$(x\otimes f_1)(y\otimes f_2)(\tau)=\int_{\widehat{G}}(x\otimes f_1)(\xi)\beta^{q}_{\xi}(y\otimes f_2)(\xi^{-1}\tau) d\xi.$$ 
And, we get
 \begin{align*}
 \left(  \psi_{\beta^{pq}}((x\otimes f_1)(y\otimes f_2)) (h)\right)(\chi) &=  \int_{\widehat{G}} \beta_{\chi^{-1}}^{pq}((x\otimes f_1)(y\otimes f_2)(\tau)) h(\tau^{-1}\chi) d\tau\\
 & = \int_{\widehat{G}} \beta_{\chi^{-1}}^{pq}\left(\int_{\widehat{G}}(x\otimes f_1)(\xi)\beta^{q}_{\xi}(y\otimes f_2)(\xi^{-1}\tau) d\xi\right) h(\tau^{-1}\chi) d\tau \\
 & = \int_{\widehat{G}} \int_{\widehat{G}} \beta_{\chi^{-1}}^{pq}\left((f_1(\xi)x)\beta^{q}_{\xi}(f_2(\xi^{-1}\tau)y) d\xi\right) h(\tau^{-1}\chi) d\tau\\
 & = \int_{\widehat{G}} \int_{\widehat{G}} f_1(\xi)f_2(\xi^{-1}\tau) \beta_{\chi^{-1}}^{pq}\left(x\beta^{q}_{\xi}(y) \right) h(\tau^{-1}\chi) d\xi d\tau.
\end{align*}
Therefore, we have 
\[
\psi_{\beta^p}(x\otimes f_1). \psi_{\beta^q}(y\otimes f_2)=\psi_{\beta^{pq}}((x\otimes f_1)(y\otimes f_2)).
\]
Since the functions $x\otimes f$ span a dense subspace of each fibre, we can extend this to all elements of the crossed products. Hence, we conclude that the family of maps $\{\psi_{\beta^p}\}_{p\in P}$ satisfy the multiplication of the crossed products $X\rtimes_\beta \widehat{G}$ and $X\rtimes_\sigma G$. Therefore, we have an isomorphism between the crossed products $X\rtimes_\beta \widehat{G}$ and $X\rtimes_\sigma G$ as product systems.
\end{proof}
\section{Hao--Ng isomorphism for product systems}\label{sec_hao_ng}
We now prove the main result of this paper, which is a Hao--Ng isomorphism for product systems. Recall that all fibres are essential and faithful, so $X$ is a faithful product system over $P$.
\begin{rem}\label{rem_injective_ideal}
  For a $C^*$-correspondence $X$ with injective left action $\varphi$, we have $(\ker\varphi)^\perp=A$, so Katsura's ideal $\varphi^{-1}(\mathcal{K}(X))\cap(\ker\varphi)^\perp$ coincides with $\varphi^{-1}(\mathcal{K}(X))$. Hence, under our standing assumption, the
  Cuntz--Pimsner algebras of \autoref{def_toeplitz_rep} and of \cite{fowler_product_systems} agree with those used in \cite{coaction_quigg} and \cite{kim_coactions}, and the results of those papers apply without change. Throughout this section we write
  \[
    I_{X}:=\varphi^{-1}(\mathcal{K}(X))
  \]
  for the ideal of $A$ on which Cuntz--Pimsner covariance is imposed.
\end{rem}
The Cuntz--Pimsner algebra $\mathcal{O}_{X\rtimes_\sigma G}$ plays a central role below, so we first check that $X\rtimes_\sigma G$ satisfies our standing assumption. Essentialness is \autoref{lem_essential}; injectivity is the following lemma.
\begin{lemma}\cite[Theorem 4.3]{kim_coactions}\label{lem_faithful}
  For each $p\in P$, the left action of $A\rtimes_\delta G$ on $X_p\rtimes_{\sigma_p}G$ is injective.
\end{lemma}
\begin{rem}\label{rem:sigma-relative}
Let $\sigma$ be a coaction of $G$ on a product system $X$ over $P$. For each $p\in P$, the coaction non-degeneracy of $(\sigma_p,\delta)$ implies
$\sigma_p(X_p)\subseteq M_{C^*(G)}(X_p\otimes C^*(G))$ \cite[Remark~2.3]{coaction_quigg}, that is,
$(1\otimes f)\cdot\sigma_p(x)\in X_p\otimes C^*(G)$ for all $f\in C^*(G)$ and $x\in X_p$. Since
$(a\otimes f)\cdot\sigma_p(x)=(\varphi_p(a)\otimes 1)\big((1\otimes f)\cdot\sigma_p(x)\big)$, it follows
that $\sigma_p(X_p)\subseteq M_{A\otimes C}(X_p\otimes C^*(G))$. We use this in \autoref{thm_coaction_X}.
\end{rem}
\begin{theorem}\label{thm_coaction_X}
  Let $\sigma$ be a coaction of a locally compact group $G$ on a product system $X$ over $P$ with essential fibers. If for each $p\in P$,
  $$\delta(I_{X_p})\subset M(A\otimes C^*(G); I_{X_p}\otimes C^*(G)),$$
  then there is a coaction $\gamma$ of $G$ on the $C^{\ast}$-algebra $\mathcal{O}_X$ making the diagram 
  \[
  \xymatrix{
    (X_p,A)\ar[rr]^{(\sigma_p,\delta)\qquad\qquad\qquad}\ar[d]_{(k_{X_p},k_A^p)}&& (M(X_p\otimes C^*(G)), M(A\otimes C^*(G)))\ar[d]^{(\overline{k_{X_p}\otimes id},\overline{k_A^p\otimes id})}\\
    \mathcal{O}_{X_p}\ar[d]_{i_p}\ar@{-->}[rr]^-{\zeta_p}_{\scriptstyle !\qquad\quad}&& M(\mathcal{O}_{X_p}\otimes C^*(G))\ar[d]^{\overline{i_p\otimes id}}\\
    \mathcal{O}_{X}\ar@{-->}[rr]^-{\gamma}_{\scriptstyle !\qquad\quad}&& M(\mathcal{O}_{X}\otimes C^*(G))
  }
  \]
  commute.
\end{theorem}
\begin{proof}
Let $\sigma$ be a coaction of $G$ on $X$, and let $k=(k_p)_{p\in P}$ be the universal Cuntz--Pimsner
representation of $X$. For each $p\in P$, let $\zeta_p$ be the coaction of $G$ on $\mathcal O_{X_p}$
given in \autoref{prop_coaction_corres_extend} by
$\zeta_p\big(k_{X_p}(x)\big)=\overline{k_{X_p}\otimes\mathrm{id}}\big(\sigma_p(x)\big)$. It is clear that
the upper half of the diagram commutes.

By \autoref{rem:sigma-relative}, $\sigma_p(x)\in M_{A\otimes C}(X_p\otimes C^*(G))$, so we can define
$\gamma_p\colon X_p\to M(\mathcal O_X\otimes C^*(G))$ by
\[
\gamma_p(x)=\overline{k_p\otimes\mathrm{id}}\big(\sigma_p(x)\big)
\]
for $x\in X_p$. Since
$\overline{k_p\otimes\mathrm{id}}=\overline{i_p\otimes\mathrm{id}}\circ\overline{k_{X_p}\otimes\mathrm{id}}$
on $M_{A\otimes C}(X_p\otimes C^*(G))$ by \autoref{lem_hom(Xp,X)}, the upper half of the diagram gives
\[
\gamma_p=\overline{i_p\otimes\mathrm{id}}\circ\overline{k_{X_p}\otimes\mathrm{id}}\circ\sigma_p
=\big(\overline{i_p\otimes\mathrm{id}}\circ\zeta_p\big)\circ k_{X_p}.
\]
Since $(k_{X_p},k_A^p)$ is Cuntz--Pimsner covariant and $\overline{i_p\otimes\mathrm{id}}\circ\zeta_p$ is a
$*$-homomorphism, so $(\gamma_p,\gamma_e)$ is a Cuntz--Pimsner covariant representation of $X_p$. For $x\in X_p$ and $y\in X_q$ by \autoref{lem:com_kp_kq} and \autoref{rem:sigma-relative},
we have
\begin{align*}
\gamma_p(x)\gamma_q(y)
&=\overline{k_p\otimes\mathrm{id}}(\sigma_p(x))\,\overline{k_q\otimes\mathrm{id}}(\sigma_q(y))\\
&=\overline{k_{pq}\otimes\mathrm{id}}(\sigma_p(x)\sigma_q(y))
=\overline{k_{pq}\otimes\mathrm{id}}(\sigma_{pq}(xy))\\
&=\gamma_{pq}(xy).
\end{align*}
Hence, $\gamma=(\gamma_p)_{p\in P}$ is a Cuntz--Pimsner covariant representation of product system $X$. Therefore, by the universal property of $\mathcal{O}_X$ there exists a $*$-homomorphism $\gamma$ from $\mathcal{O}_X$ to $M(\mathcal{O}_X\otimes C^*(G))$ such that $\gamma_p(k_{X_p}(x)) = \gamma|_{X_p}(x)$ for all $p\in P$. It is easy to check that $\gamma$ is a coaction of $G$ on $\mathcal{O}_X$. Also, It is clear that the bigger diagram commutes.

  Now, we will show that the lower half of the diagram also commutes. For $x\in X_p$, we have $\gamma\bigl(i_p(k_{X_p}(x))\bigr) = \gamma\bigl(k_p(x)\bigr)$. On the other hand
  \[
    \bigl(\overline{i_p \otimes \mathrm{id}} \circ \zeta_p\bigr)\bigl(k_{X_p}(x)\bigr)  = \bigl(\overline{i_p \otimes \mathrm{id}}\bigr)\bigl(\overline{k_{X_p} \otimes \mathrm{id}}\bigr)\bigl(\sigma_p(x)\bigr) = \overline{k_p \otimes \mathrm{id}}\bigl(\sigma_p(x)\bigr) = \gamma\bigl(k_p(x)\bigr).
  \]
  Therefore, the lower half of the diagram commutes.
\end{proof}
\begin{cor}\label{cor_psi_p}
  Let $\sigma$ be a coaction of $G$ on a product system $X$ satisfying the
  hypothesis of \autoref{thm_coaction_X}, and let $p\in P$. Then there is a
  $*$-homomorphism
  $i_p\rtimes G\colon\mathcal{O}_{X_p}\rtimes_{\zeta_p}G\to\mathcal{O}_X\rtimes_\gamma G$
  such that
  \[
    (i_p\rtimes G)\big(j_{\mathcal{O}_{X_p}}(c)\,j_G(f)\big)
    =j_{\mathcal{O}_X}(i_p(c))\,j_G(f)
    \qquad(c\in\mathcal{O}_{X_p},\ f\in C_0(G)).
  \]
\end{cor}

\begin{proof}
  By \autoref{thm_coaction_X}, the diagram
  \[
  \begin{tikzcd}[column sep=huge, row sep=large]
  \mathcal{O}_{X_p} \arrow[r, "\zeta_p"] \arrow[d, "i_p"'] & M(\mathcal{O}_{X_p} \otimes C^*(G)) \arrow[d, "\overline{i_p \otimes \mathrm{id}}"] \\
  \mathcal{O}_{X} \arrow[r, "\gamma"] & M(\mathcal{O}_{X} \otimes C^*(G))
  \end{tikzcd}
  \]
  commutes, that is, $i_p$ is $\zeta_p$--$\gamma$ equivariant. Since $i_p$ is
  nondegenerate by \autoref{lem_hom(Xp,X)}(2), the pair
  $(j_{\mathcal{O}_X}\circ i_p,\,j_G)$ is a covariant homomorphism of
  $(\mathcal{O}_{X_p},\zeta_p)$ in $M(\mathcal{O}_X\rtimes_\gamma G)$. Its
  integrated form, given by the universal property of the crossed product, is
  the required map $i_p\rtimes G$.
\end{proof}
\begin{prop}\label{prop_pi_cuntz_pimsner}
  Let $\sigma$ be a coaction of $G$ on a product system $X$ over $P$, let $k^{X\rtimes_{\sigma} G}=(k^{X\rtimes_{\sigma} G}_p)_{p\in P}$ be the universal Cuntz--Pimsner covariant representation of $X\rtimes_\sigma G$, and put $\pi_p:=\overline{k^{X\rtimes_{\sigma} G}_p}\circ j_{X_p}$ for $p\in P$. Then $\pi=(\pi_p)_{p\in P}$ is a Cuntz--Pimsner covariant representation of $X$ in $M(\mathcal{O}_{X\rtimes_\sigma G})$.
\end{prop}
\begin{proof}
  We first check that $\pi_p$ is well--defined. By \autoref{lem_essential}, the fibres of
$X\rtimes_\sigma G$ are essential, and
\autoref{thm:relative-extension} gives the extension $\overline{k^{X\rtimes_{\sigma} G}_p}$ on
$M_{A\rtimes_{\sigma_e}G}(X_p\rtimes_{\sigma_p}G)$. Since
$X_p\rtimes_{\sigma_p}G=\overline{\operatorname{span}}\,j_G(C_0(G))\,j_{X_p}(X_p)$
\cite[Proposition~3.9]{book_categorical}, we have
$j_A(a)j_G(f)\cdot j_{X_p}(x)\in X_p\rtimes_{\sigma_p}G$ for $a\in A$ and $f\in C_0(G)$, and these
elements $j_A(a)j_G(f)$ span a dense subspace of $A\rtimes_\delta G$. Thus $j_{X_p}(X_p)\subseteq M_{A\rtimes_{\sigma_e}G}(X_p\rtimes_{\sigma_p}G)$ and hence $\pi_p$ is well-defined.

For each $p\in P$, the correspondence homomorphism
$(j_{X_p},j_A)\colon(X_p,A)\to\big(M(X_p\rtimes_{\sigma_p}G),M(A\rtimes_\delta G)\big)$ is Cuntz--Pimsner
covariant by \cite[Corollary 4.6]{coaction_quigg}, since the left action of $A$ on $X_p$ is injective. As
$(k^{X\rtimes_{\sigma} G}_p,k^{X\rtimes_{\sigma} G}_e)$ is a Cuntz--Pimsner covariant representation of $X_p\rtimes_{\sigma_p}G$
with $k^{X\rtimes_{\sigma} G}_e$ nondegenerate, the composition
$(\pi_p,\pi_e)=\big(\overline{k^{X\rtimes_{\sigma} G}_p}\circ j_{X_p},\ \overline{k^{X\rtimes_{\sigma} G}_e}\circ j_A\big)$ is a
Cuntz--Pimsner covariant representation of $X_p$ in $M(\mathcal O_{X\rtimes_\sigma G})$ by
\cite[Theorem 3.5]{KALISZEWSKI20131}.

  Next, we show that the family $\pi$ is multiplicative. Let $x\in X_p$, $y\in X_q$ and $c\in A\rtimes_\delta G$. Then $j_{X_q}(y)\cdot c\in X_q\rtimes_{\sigma_q}G$; write $j_{X_q}(y)\cdot c=c'\cdot\xi$ with $c'\in A\rtimes_\delta G$ and $\xi\in X_q\rtimes_{\sigma_q}G$ (Cohen--Hewitt and \autoref{lem_essential}). Using \autoref{lem_j_multiplicative}, we get
  \begin{align*}
    \pi_p(x)\pi_q(y)(k^{X\rtimes_{\sigma} G}_{e})(c)&=\overline{k^{X\rtimes_{\sigma} G}_p}(j_{X_p}(x))\overline{k^{X\rtimes_{\sigma} G}_q}(j_{X_q}(y))(k^{X\rtimes_{\sigma} G}_{e})(c)\\
    &=\overline{k^{X\rtimes_{\sigma} G}_p}(j_{X_p}(x))(k^{X\rtimes_{\sigma} G}_{e})(c')k^{X\rtimes_{\sigma} G}_{q}(\xi)\\
    &=k^{X\rtimes_{\sigma} G}_{pq} \big((j_{X_p}(x)\cdot c')\cdot\xi\big)\\
    &=k^{X\rtimes_{\sigma} G}_{pq}\big(j_{X_p}(x)\cdot(j_{X_q}(y)\cdot c)\big)\\
    &=k^{X\rtimes_{\sigma} G}_{pq}\big(j_{X_{pq}}(xy)\cdot c\big)
     =\pi_{pq}(xy)(k^{X\rtimes_{\sigma} G}_{e})(c).
  \end{align*}
  Hence, $\pi=(\pi_p)_{p\in P}\colon X\to M(\mathcal{O}_{X\rtimes_\sigma G})$ is a Cuntz--Pimsner covariant representation of $X$.
\end{proof}
\begin{theorem}\label{thm_hao_ng_ps}
  Let $\sigma$ be a coaction of a group $G$ on a product system $X$ over $P$. Suppose that for each $p\in P$, 
  $$\delta(I_{X_p})\subset M(A\otimes C^*(G); I_{X_p}\otimes C^*(G)),$$
  and let $\gamma$ be the induced coaction of $G$ on the $C^{\ast}$-algebra $\mathcal{O}_X$ from \autoref{thm_coaction_X}. Then,
  $$\mathcal{O}_{X \rtimes_{\sigma} G} \cong \mathcal{O}_X \rtimes_{\gamma} G.$$
\end{theorem}
\begin{proof}
  Let $\sigma$ be a coaction of $G$ on $X$, and $\gamma$ is the induced coaction of $G$ on $\mathcal{O}_X$. For each $p\in P$ from \cite[Proposition 5.4]{kim_coactions} we have $\Psi_{X_p}:X_p\rtimes_{\sigma_p} G \to \mathcal{O}_{X_p}\rtimes_{\zeta_p} G$ is a nondegenerate representation defined by 
  $$\Psi_{X_p}(j_{X_p}(x)j_G(f))=j_{\mathcal{O}_{X_p}}(k_{X_p}(x))j_G(f).$$ 
  By \cite[Corollary 5.8]{kim_coactions} $\Psi_{X_p}$ is a Cuntz--Pimsner covariant representation. For each $p\in P$, let $\Psi_p=(i_p \rtimes G) \circ \Psi_{X_p}$ be the composition of the canonical map $i_p \rtimes G$ and $\Psi_{X_p}$, by \autoref{cor_psi_p} for $x\in X_p$ and $f\in C_0(G)$, we have
  $$\Psi_p(j_{X_p}(x)j_G(f))=j_{\mathcal{O}_X}(k_{p}(x))j_G(f).$$
  Since $\Psi_p$ is composition of Cuntz--Pimsner covariant representation $\Psi_{X_p}$ and $*$-homomorphism $i_p \rtimes G$, from \cite[Lemma 2.5]{coaction_quigg} we get that $\Psi_p$ is a Cuntz--Pimsner covariant representation.

  Our next claim is that $\Psi_p$ is multiplicative. Let $x\in X_p, y\in X_q$ and $f_1,f_2\in C_0(G)$, take $j_G(f_1)j_{X_q}(y)=\lim \sum j_{X_q}(y_i)j_G(f_1^i)$ for $y_i\in X_q$ and $f_1^i\in C_0(G)$. Then
  \begin{equation*}
  \begin{split}
    \Psi_{pq}(j_{X_p}(x)j_G(f_1)j_{X_q}(y)j_G(f_2))&= \Psi_{pq}(j_{X_p}(x)\lim \sum j_{X_q}(y_i)j_G(f_1^i)j_G(f_2))\\
    &= \lim \sum\Psi_{pq}(j_{X_{pq}}(x y_i)j_G(f_1^i f_2))\\
    &= \lim \sum j_{\mathcal{O}_X}(k_{pq}(x y_i))j_G(f_1^i f_2)\\
    &= \lim \sum j_{\mathcal{O}_X}(k_p(x))j_{\mathcal{O}_X}(k_{q}(y_i))j_G(f_1^i) j_G(f_2)\\
    &= \lim \sum j_{\mathcal{O}_X}(k_p(x))[(\overline{\mathrm{id}\otimes \lambda})\circ \gamma (k_{q}(y_i))]j_G(f_1^i) j_G(f_2).
  \end{split}
  \end{equation*}
  Observe that,
  \begin{equation*}
  \begin{split}
    (\overline{\mathrm{id}\otimes \lambda})\circ \gamma (k_{q}(y_i)) &= (\overline{\mathrm{id}\otimes \lambda})\circ \gamma_q (y_i) = (\overline{\mathrm{id}\otimes \lambda})\circ \overline{k_q\otimes \mathrm{id}} (\sigma_q (y_i))\\
    &= (\overline{k_q\otimes \mathrm{id}})\circ (\overline{\mathrm{id}\otimes \lambda}) (\sigma_q (y_i))  = (\overline{k_q\otimes \mathrm{id}})\circ (j_{X_q} (y_i)).
  \end{split}
  \end{equation*}
  Therefore, we have
  \begin{equation*}
  \begin{split}
    \Psi_{pq}(j_{X_p}(x)j_G(f_1)j_{X_q}(y)j_G(f_2))&= \lim \sum j_{\mathcal{O}_X}(k_p(x))[(\overline{k_q\otimes \mathrm{id}})\circ (j_{X_q} (y_i)j_G(f_1^i))] j_G(f_2)\\
    &= j_{\mathcal{O}_X}(k_p(x))[(k_q\otimes \mathrm{id})\circ (j_G(f_1)j_{X_q} (y))] j_G(f_2)\\
    &= j_{\mathcal{O}_X}(k_p(x))j_G(f_1)[(k_q\otimes \mathrm{id})\circ (j_{X_q} (y))] j_G(f_2)\\
    &= (j_{\mathcal{O}_X}(k_p(x))j_G(f_1))(j_{\mathcal{O}_X}(k_q(y)) j_G(f_2))\\
    &= \Psi_p(j_{X_p}(x)j_G(f_1))\Psi_q(j_{X_q}(y) j_G(f_2)).
  \end{split}
  \end{equation*}
  Hence, by the universal property of the Cuntz--Pimsner algebra $\mathcal{O}_{X\rtimes_\sigma G}$, there exists a $*$-homomorphism 
  $$\Psi:\mathcal{O}_{X\rtimes_\sigma G}\to \mathcal{O}_X\rtimes_\gamma G$$ 
  such that $\Psi\circ k^{X\rtimes_{\sigma} G}_p=\Psi_p$ for all $p\in P$. It is clear that the map $\Psi$ is surjective.
  
  We construct a $*$-homomorphism $\Phi\colon\mathcal{O}_X\rtimes_\gamma G\to M(\mathcal{O}_{X\rtimes_\sigma G})$ such that $\Phi\circ\Psi$ is the inclusion of $\mathcal{O}_{X\rtimes_\sigma G}$ in its multiplier algebra.
  
  Let $\mu:=\overline{(k^{X\rtimes_{\sigma} G}_{e})}\circ j_G\colon C_0(G)\to M(\mathcal O_{X\rtimes_\sigma G})$; it is nondegenerate. By \autoref{prop_pi_cuntz_pimsner}, $\pi_p:=\overline{(k^{X\rtimes_{\sigma} G}_{p})}\circ j_{X_p}\colon X_p\to M(\mathcal O_{X\rtimes_\sigma G})$ is a Cuntz--Pimsner covariant representation of the product system $X$. By the universal property of $\mathcal{O}_X$, there is a nondegenerate homomorphism
\[
  \varrho\colon \mathcal{O}_X \to M(\mathcal{O}_{X\rtimes_\sigma G})
  \quad\text{such that}\quad
  \varrho\circ k_p=\pi_p \ \text{ for all } p\in P.
\]
 Moreover, we claim that $(\varrho,\mu)$ is a covariant representation of $(\mathcal O_X,G,\gamma)$. Let $x\in X_p$
 \begin{equation*}
 \begin{split}
  \overline{\varrho\otimes \mathrm{id}}\circ \gamma (k_p(x))& = \overline{\varrho\otimes \mathrm{id}}\big(\gamma_p(x)\big)= \overline{\varrho\otimes \mathrm{id}}\big(\overline{k_{p}\otimes \mathrm{id}}(\sigma_p(x))\big)\\ 
  & = \overline{\varrho\circ k_p \otimes \mathrm{id}}(\sigma_p(x))= \overline{\pi_p \otimes \mathrm{id}}(\sigma_p(x)).
 \end{split}
 \end{equation*}
 Let $u=\overline{\mu\otimes \mathrm{id}}(w_G)$. Since, $(\pi_p,\pi_e,\mu)$ is $(\sigma_p,\delta)$-covariant, we have
 \begin{equation*}
 \begin{split}
   \overline{\pi_p \otimes \mathrm{id}}(\sigma_p(x)) &= u(\pi_p(x)\otimes 1)u^*= \Ad u(\varrho(k_p(x))\otimes 1).
 \end{split}
 \end{equation*}
 Hence, we have $\overline{\varrho\otimes \mathrm{id}}\circ \gamma (k_p(x)) = \Ad u(\varrho(k_p(x))\otimes 1)$. Since $k_p(X_p)$ generates $\mathcal O_X$, we get that $(\varrho,\mu)$ is a covariant representation of $(\mathcal O_X,G,\gamma)$. Then, we get the integrated homomorphism 
 $$\Phi:=\varrho\rtimes\mu\colon\mathcal O_X\rtimes_\gamma G\to M(\mathcal O_{X\rtimes_\sigma G})$$ 
 with $\Phi\big(j_{\mathcal O_X}(c)\,j_G(f)\big)=\varrho(c)\,\mu(f)$.

Next we prove that $\Phi\circ\Psi$ is the inclusion of $\mathcal O_{X\rtimes_\sigma G}$ in its multiplier algebra. For $x\in X_p$ and $f\in C_0(G)$,
\begin{align*}
  \Phi\Big(\Psi\big(k^{X\rtimes_{\sigma} G}_{p}(j_{X_p}(x)\,j_G(f))\big)\Big)&=\Phi\Big(\Psi_p\big(j_{X_p}(x)\,j_G(f)\big)\Big)\\
  &=\Phi\big(j_{\mathcal O_X}(k_p(x))\,j_G(f)\big)
   =\varrho(k_p(x))\,\mu(f)\\
  &=\overline{k^{X\rtimes_{\sigma} G}_{p}}\big(j_{X_p}(x)\big)\,\overline{k^{X\rtimes_{\sigma} G}_{e}}\big(j_G(f)\big)
   =k^{X\rtimes_{\sigma} G}_{p} \big(j_{X_p}(x)\,j_G(f)\big),
\end{align*}
where the last equality holds because $j_{X_p}(x)\,j_G(f)\in X_{p} \rtimes G$ and $\overline{k^{X\rtimes_{\sigma} G}_{p}}$ is compatible with $\overline{k^{X\rtimes_{\sigma} G}_{e}}$. Since $X_p \rtimes G$ is the closed span of the elements $j_{X_p}(x)\,j_G(f)$, these elements, for $p\in P$, generate $\mathcal O_{X\rtimes_{\sigma} G}$, so $\Phi\circ\Psi$ is the inclusion. In particular $\Psi$ is injective, and since we have already shown that it is surjective, it is an isomorphism.
\end{proof}

The method of the preceding proof is not specific to coactions. Its two main ingredients, namely fibrewise information about a single correspondence and the construction of an inverse via relative multipliers, apply equally to group actions. We now use them to revisit the result of Deaconu and Huang \cite[Theorem 3.5]{deaconu_huang}, which was proved for row-finite product systems over $\mathbb N^k$. The next theorem shows that, under our standing assumption that the fibres are essential and faithful, neither restriction is needed.
\begin{theorem}\label{thm:DH-general}
Let $\beta$ be an action of a locally compact group $G$ on a product system $X$ over $P$, and let $\alpha:=\beta^e$. Then there is a strongly continuous action $\gamma$ of $G$ on $\mathcal O_X$ such that 
\[
\gamma_s(k_p(x))=k_p(\beta^p_s(x))\qquad(s\in G,\ p\in P,\ x\in X_p).
\]
If, moreover, $G$ is amenable, then 
$$\mathcal O_X\rtimes_\gamma G\cong\mathcal O_{X\rtimes_\beta G}.$$
\end{theorem}
\begin{proof}
  Fix $s\in G$ and $p\in P$. For $T\in\mathcal L(X_p)$ put $\tau^p_s(T):=\beta^p_s\circ T\circ\beta^p_{s^{-1}}$. The compatibility of $\beta^p_s$ with $\alpha_s$ shows that $\tau^p_s(T)$ is adjointable, with adjoint $\tau^p_s(T^*)$, and for $a\in A$ and $x,y\in X_p$ we have
  \[
    \tau^p_s(\varphi_p(a))=\varphi_p(\alpha_s(a))\qquad \text{and}\qquad
    \tau^p_s(\Theta_{x,y})=\Theta_{\beta^p_s(x),\beta^p_s(y)}
  \]
Hence $\tau^p$ is an action of $G$ on $\mathcal L(X_p)$ which restricts to a strongly continuous action on $\mathcal K(X_p)$. In particular, $\varphi_p(\alpha_s(a))=\tau^p_s(\varphi_p(a))$ is compact whenever $\varphi_p(a)$ is, so $\alpha_s(I_{X_p})\subseteq I_{X_p}$; applying this to $s^{-1}$ gives $\alpha_s(I_{X_p})=I_{X_p}$.

Now let $\psi_p:=k_p\circ\beta^p_s$ for $p\in P$. Since $\beta$ is multiplicative and each $(\beta^p_s,\alpha_s)$ is compatible with the operations of $X_p$, the family $\psi=(\psi_p)_{p\in P}$ is a Toeplitz representation of $X$, and on rank-one operators
\[
\psi_p^{(1)}(\Theta_{x,y})=k_p(\beta^p_s(x))k_p(\beta^p_s(y))^*=k_p^{(1)}\big(\tau^p_s(\Theta_{x,y})\big),
\]
so $\psi_p^{(1)}=k_p^{(1)}\circ\tau^p_s$ on $\mathcal K(X_p)$. Hence, for $a\in I_{X_p}$,
\[
\psi_p^{(1)}(\varphi_p(a))=k_p^{(1)}\big(\tau^p_s(\varphi_p(a))\big)
=k_p^{(1)}\big(\varphi_p(\alpha_s(a))\big)=k_e(\alpha_s(a))=\psi_e(a),
\]
where the third equality uses $\alpha_s(a)\in I_{X_p}$ and the Cuntz--Pimsner covariance of $k$. Thus $\psi$ is Cuntz--Pimsner covariant, and the universal property of $\mathcal O_X$ gives an endomorphism $\gamma_s$ of $\mathcal O_X$ with $\gamma_s\circ k_p=k_p\circ\beta^p_s$ for all $p\in P$. Checking on generators, $\gamma_s\gamma_t=\gamma_{st}$ and $\gamma_e=\mathrm{id}$, so each $\gamma_s$ is an automorphism. Finally, $s\mapsto\gamma_s(c)$ is continuous for $c$ in the dense $*$-subalgebra generated by $\bigcup_pk_p(X_p)$, since each $\beta^p$ is strongly continuous; as every $\gamma_s$ is isometric, it is continuous.

From now on assume that $G$ is amenable, let $\Psi_p\colon X_p\rtimes_{\beta^p}G\to\mathcal O_X\rtimes_\gamma G$ defined by
\[
\Psi_p(\zeta):=k_p\circ\zeta\in C_c(G,\mathcal O_X)\subseteq\mathcal O_X\rtimes_\gamma G
\]
for $\zeta\in C_c(G,X_p)$, and extended by continuity. The computations in the proof of \cite[Theorem~3.5]{deaconu_huang}, which use only $\gamma_r\circ k_q=k_q\circ\beta^q_r$, show that $\Psi=(\Psi_p)_{p\in P}$ is a Toeplitz representation of $X\rtimes_\beta G$.

For Cuntz--Pimsner covariance, note that $k_p^{(1)}\circ\tau^p_s=\gamma_s\circ k_p^{(1)}$. By functoriality of full crossed products, the equivariant homomorphism $k_p^{(1)}$ induces a homomorphism $k_p^{(1)}\rtimes G\colon\mathcal K(X_p)\rtimes_{\tau^p}G\to\mathcal O_X\rtimes_\gamma G$, given by $F\mapsto k_p^{(1)}\circ F$ on $C_c(G,\mathcal K(X_p))$. By \cite{hao_ng_iso}, there is an isomorphism $\Lambda\colon\mathcal K(X_p\rtimes_{\beta^p} G)\to\mathcal K(X_p)\rtimes_{\tau^p}G$ whose inverse lets $F\in C_c(G,\mathcal K(X_p))$ act on $X_p\rtimes_{\beta^p} G$ by
\[
(F\cdot\zeta)(s)=\int_G F(t)\,\beta^p_t\big(\zeta(t^{-1}s)\big)\,dt .
\]
The computation in the proof of \cite[Theorem 3.5]{deaconu_huang} shows that $\Psi_p^{(1)}$ and $(k_p^{(1)}\rtimes G)\circ\Lambda$ agree on rank-one operators, and hence
\[
\Psi_p^{(1)}=(k_p^{(1)}\rtimes G)\circ\Lambda .
\]
Now let $f\in C_c(G,I_{X_p})$. Since $\varphi_p$ is contractive and $\varphi_p(I_{X_p})\subseteq\mathcal K(X_p)$, the function $\varphi_p\circ f$ belongs to $C_c(G,\mathcal K(X_p))$, and for $\zeta\in C_c(G,X_p)$,
\[
\big((\varphi_p\circ f)\cdot\zeta\big)(s)=\int_G f(t)\,\beta^p_t\big(\zeta(t^{-1}s)\big)\,dt=(f\cdot\zeta)(s).
\]
Thus $\varphi_{X_p\rtimes_{\beta^p} G}(f)=\Lambda^{-1}(\varphi_p\circ f)$, and the Cuntz--Pimsner covariance of $k$ gives
\[
\Psi_p^{(1)}\big(\varphi_{X_p\rtimes_{\beta^p} G}(f)\big)=(k_p^{(1)}\rtimes G)(\varphi_p\circ f)=k_p^{(1)}\circ\varphi_p\circ f=k_e\circ f=\Psi_e(f).
\]
By continuity this holds for all $f\in I_{X_p}\rtimes_\alpha G$, which equals $I_{X_p\rtimes_{\beta^p} G}$ since $G$ is amenable \cite[Proposition 2.7]{hao_ng_iso}. Thus $\Psi$ is Cuntz--Pimsner covariant and induces $\Psi\colon\mathcal O_{X\rtimes_\beta G}\to\mathcal O_X\rtimes_\gamma G$, which is surjective, since its image contains the elements
$i_{\mathcal{O}_X}(k_p(x))i_G(f)$ and $i_G(f)i_{\mathcal{O}_X}(k_p(x))$ for
$p\in P$, $x\in X_p$ and $f\in C_c(G)$, and these generate
$\mathcal{O}_X\rtimes_\gamma G$.

Next we construct the inverse of $\Psi$. Let $k^{X\rtimes_{\beta} G}=(k^{X\rtimes_{\beta} G}_p)_{p\in P}$ be the universal Cuntz--Pimsner covariant representation of $X\rtimes_\beta G$. By \autoref{thm_action_ps_essential}, the fibres $X_p\rtimes_{\beta^p}G$ are essential, and hence $k^{X\rtimes_{\beta} G}_e$ is nondegenerate by \cite[Lemma 2.13]{fowler_product_systems}. 
Since $G$ is amenable, the full and reduced crossed products coincide. Regarding the
action $\beta^p$ as a coaction of the Hopf $C^*$-algebra $C_0(G)$
by \cite[Theorem A.5]{kim_coactions}, we see from \cite[Theorem 4.3]{kim_coactions} and \cite[Corollary B.7]{kim_coactions} that
the left action of $A\rtimes_\alpha G$ on $X_p\rtimes_{\beta^p}G$ is injective, because
$\varphi_p$ is injective. 
Let $(i_A,i_G)$ be the canonical covariant pair of $(A,G,\alpha)$ in $M(A\rtimes_\alpha G)$, and for $x\in X_p$ let $i_{X_p}(x)\in M(X_p\rtimes_{\beta^p}G)$ be the multiplier $(i_{X_p}(x)c)(s)=x\,c(s)$ for $c\in C_c(G,A)$. A direct computation gives
\[
i_{X_p}(x)^*i_{X_p}(y)=i_A(\langle x,y\rangle)\qquad\text{and}\qquad
i_G(t)\,i_{X_p}(x)=i_{X_p}(\beta^p_t(x))\,i_G(t).
\]
By \cite[Proposition 4.1]{KALISZEWSKI20131}, $i_{X_p}(X_p)\subseteq M_{A\rtimes_\alpha G}(X_p\rtimes_{\beta^p}G)$, so \autoref{thm:relative-extension} allows us to define
\[
\pi_p:=\overline{k^{X\rtimes_{\beta} G}_p}\circ i_{X_p},\qquad u_t:=\overline{k^{X\rtimes_{\beta} G}_e}(i_G(t)).
\]
We claim that $\pi=(\pi_p)_{p\in P}$ is a Cuntz--Pimsner covariant representation of $X$ in $M(\mathcal O_{X\rtimes_\beta G})$. First we show that $\pi$ is multiplicative. For $x\in X_p$ and $\eta\in C_c(G,X_q)$, let $x\eta\in C_c(G,X_{pq})$ be the function $s\mapsto x\,\eta(s)$, and for $c\in C_c(G,A)$ we get
\[
\big((i_{X_p}(x)c)\,\eta\big)(s)=\int_G x\,c(t)\,\beta^q_t\big(\eta(t^{-1}s)\big)\,dt=x\,(c\cdot\eta)(s).
\]
Also, $x\,\big(i_{X_q}(y)c\big)(s)=x\,y\,c(s)=\big(i_{X_{pq}}(xy)\,c\big)(s)$ and hence by continuity, for all $c\in A\rtimes_\alpha G$ and $\eta\in X_q\rtimes_{\beta^q}G$ we get,
\begin{equation}\label{eq:mult-identities}
(i_{X_p}(x)c)\,\eta=x\,(c\cdot\eta),\qquad x\,(i_{X_q}(y)c)=i_{X_{pq}}(xy)\,c.
\end{equation}
Now let $x\in X_p$, $y\in X_q$ and $c\in A\rtimes_\alpha G$. Since $X_q\rtimes_{\beta^q} G$ is essential, we can write $i_{X_q}(y)c=c'\cdot\xi$ with $c'\in A\rtimes_\alpha G$ and $\xi\in X_q\rtimes_{\beta^q}G$. Using \autoref{thm:relative-extension}, the multiplicativity of $k^{X\rtimes_{\beta} G}$ and \eqref{eq:mult-identities}, we get
\begin{align*}
\pi_p(x)\pi_q(y)\,k^{X\rtimes_{\beta} G}_e(c)&=\pi_p(x)\,k^{X\rtimes_{\beta} G}_q(i_{X_q}(y))k^{X\rtimes_{\beta} G}_e(c)=\pi_p(x)\,k^{X\rtimes_{\beta} G}_q(c'\cdot\xi)\\
&=\pi_p(x)\,k^{X\rtimes_{\beta} G}_e(c')\,k^{X\rtimes_{\beta} G}_q(\xi)=k^{X\rtimes_{\beta} G}_p\big(i_{X_p}(x)c'\big)\,k^{X\rtimes_{\beta} G}_q(\xi)\\
&=k^{X\rtimes_{\beta} G}_{pq}\big((i_{X_p}(x)c')\,\xi\big)=k^{X\rtimes_{\beta} G}_{pq}\big(x\,(i_{X_q}(y)c)\big)\\
&=k^{X\rtimes_{\beta} G}_{pq}\big(i_{X_{pq}}(xy)\,c\big)=\pi_{pq}(xy)\,k^{X\rtimes_{\beta} G}_e(c).
\end{align*}
Using non-degeneracy of $k^{X\rtimes_{\beta} G}_e$, we get, $\pi_p(x)\pi_q(y)=\pi_{pq}(xy)$ for all $x\in X_p$ and $y\in X_q$.

Since $(i_{X_p},i_A)$ is Cuntz--Pimsner covariant \cite[Proposition 4.1]{KALISZEWSKI20131} and $(k^{X\rtimes_{\beta} G}_p,k^{X\rtimes_{\beta} G}_e)$ is Cuntz--Pimsner covariant, the composition $(\pi_p,\pi_e)=\big(\overline{k^{X\rtimes_{\beta} G}_p}\circ i_{X_p},\ \overline{k^{X\rtimes_{\beta} G}_e}\circ i_A\big)$ is Cuntz--Pimsner covariant by \cite[Theorem 3.5]{KALISZEWSKI20131}. Hence, by the universal property of $\mathcal O_X$, there is a nondegenerate homomorphism $\rho\colon\mathcal O_X\to M(\mathcal O_{X\rtimes_\beta G})$ with $\rho\circ k_p=\pi_p$ for all $p\in P$.

Moreover, since $i_{X_p}(\beta^p_t(x))=i_G(t)\,i_{X_p}(x)\,i_G(t)^*$, and using \autoref{thm:relative-extension} gives
\[
\rho\big(\gamma_t(k_p(x))\big)=\pi_p\big(\beta^p_t(x)\big) =\overline{k^{X\rtimes_{\beta} G}_p}\big(i_G(t)\,i_{X_p}(x)\,i_G(t)^*\big)=u_t\,\rho(k_p(x))\,u_t^*.
\]
Since $\bigcup_pk_p(X_p)$ generates $\mathcal O_X$, $(\rho,u)$ is a covariant representation of $(\mathcal O_X,G,\gamma)$. Let $\Phi:=\rho\rtimes u$. For $f\in C_c(G)$ and $x\in X_p$, the element $f\otimes x\colon s\mapsto f(s)\,x$ of $X_p\rtimes_{\beta^p}G$ equals $i_{X_p}(x)\cdot i_G(f)$, and $\Psi\big(k^{X\rtimes_{\beta} G}_p(f\otimes x)\big)=i_{\mathcal O_X}(k_p(x))\,i_G(f)$. Therefore, by \autoref{thm:relative-extension},
\[
\Phi\big(\Psi(k^{X\rtimes_{\beta} G}_p(f\otimes x))\big)=\rho(k_p(x))\,u(f)
=\overline{k^{X\rtimes_{\beta} G}_p}(i_{X_p}(x))\,\overline{k^{X\rtimes_{\beta} G}_e}(i_G(f))=k^{X\rtimes_{\beta} G}_p(f\otimes x).
\]
Since the elements $f\otimes x$ span a dense subspace of $X_p\rtimes_{\beta^p}G$, their images under the $k^{X\rtimes_{\beta} G}_p$ generate $\mathcal O_{X\rtimes_\beta G}$. Hence $\Phi\circ\Psi$ is the inclusion of $\mathcal O_{X\rtimes_\beta G}$ in its multiplier algebra, so $\Psi$ is injective, and therefore an isomorphism.
\end{proof}
\section{Applications}
In \cite[Theorem 2.4]{quigg_skew_product}, the Kaliszewski, Quigg and Raeburn proved that for a directed graph $\Lambda$ labelled by a discrete group $G$, the crossed product of the graph $C^{\ast}$-algebra $C^*(\Lambda)$ by the coaction induced by the labelling is isomorphic to the graph $C^{\ast}$-algebra of the skew-product graph $\Lambda \times_c G$. 
Pask, Quigg and Raeburn extended this result to $k$-graphs in \cite[Theorem 7.1]{quigg_k-graphs}. In this section we recover both results as a special case of the Hao--Ng isomorphism for product systems. 
We begin with the definition of the skew product, using the convention of \cite{quigg_k-graphs}, which differs from \cite[Definition 5.1]{kumjian_higher_rank_graph} only in the side on which the labels act.
\begin{definition}\cite[Definition 6.4]{quigg_k-graphs}
  Let $G$ be a discrete group, $(\Lambda, d)$ be a $k$-graph. For given functor $c:\Lambda\to G$, define the skew product $\Lambda \times_c G$ as follows: 
  \begin{enumerate}
     \item The objects are $\Lambda^0\times G$ and the morphisms are $\Lambda\times G$, with
           \[ s(\omega,g)=(s(\omega),g)\quad\text{and}\quad r(\omega,g)=(r(\omega),c(\omega)g). \]
     \item If $s(\omega)=r(\tau)$, then $(\omega,c(\tau)g)$ and $(\tau,g)$ are composable and
           $(\omega,c(\tau)g)(\tau,g)=(\omega\tau,g)$.
     \item $d(\omega,g)=d(\omega)$.
  \end{enumerate}
  We call the functor $c$ a labelling of $\Lambda$ by $G$.
\end{definition}
  Let $c$ be a labelling of a row-finite $k$-graph $\Lambda$ without sources by a discrete group $G$,
  and for $g\in G$, $u_g$ denote the corresponding unitary in $C^*(G)$. Since
  $\{s_\omega\otimes u_{c(\omega)},\,p_v\otimes1\}$ is a Cuntz--Krieger $\Lambda$-family in
  $C^*(\Lambda)\otimes C^*(G)$, the universal property of $C^*(\Lambda)$ gives a homomorphism
  $\widetilde\sigma\colon C^*(\Lambda)\to C^*(\Lambda)\otimes C^*(G)$ with
  \[
   \widetilde\sigma(s_\omega)=s_\omega\otimes u_{c(\omega)}\quad\text{and}\quad
   \widetilde\sigma(p_v)=p_v\otimes1,
  \]
  for $\omega\in\Lambda,\ v\in\Lambda^0$. Moreover, $\widetilde\sigma$ is a coaction of $G$ on $C^*(\Lambda)$ by \cite[Theorem 7.1]{quigg_k-graphs}.
  In the following remark we show that $\widetilde\sigma$ is precisely the coaction induced, via
  \autoref{thm_coaction_X}, by a natural coaction of $G$ on the product system $X(\Lambda)$.
\begin{rem}\label{rem_higher_rank_coactions}
    Let $(\Lambda, d)$ be row-finite higher rank $k$-graph without any sources, and $c:\Lambda\to G$ be a labelling of $\Lambda$ by $G$. Recall that $X_n(\Lambda)$ is the $C^*$-correspondence over $C_0(\Lambda^0)$, for given a path $\omega\in \Lambda^n$, the characteristic function $\chi_\omega$ is an element of $X_n(\Lambda)$. Since characteristic functions $\chi_\omega$ for $\omega\in \Lambda^n$ form a span a dense subspace of $X_n(\Lambda)$, we can define a coaction $\sigma_n$ of $G$ on $X_n(\Lambda)$ by defining it on the basis elements as follows:
    \[
      \sigma_n: X_n(\Lambda) \to X_n(\Lambda) \otimes C^\ast(G);\quad \sigma_n(\chi_{\omega})=\chi_\omega\otimes u_{c(\omega)}
    \]    
    which extends to a coaction of $G$ on $X_n(\Lambda)$ by linearity and continuity. Moreover, $\sigma=(\sigma_n)_{n\in \N^k}$ is a coaction of group $G$ on the product system $X(\Lambda)=\bigsqcup_{n\in \mathbb{N}^k}X_n(\Lambda)$. Since $\sigma_e$ is trivial the hypothesis of \autoref{thm_coaction_X} is satisfied. And hence by \autoref{thm_coaction_X} there is an induced coaction $\gamma$ of group $G$ on $\mathcal{O}_{X(\Lambda)} \cong C^{\ast}(\Lambda)$. Moreover, the induced coaction $\gamma$ is same as the coaction $\widetilde{\sigma}$ in the sense of following commutative diagram 
\[
\begin{tikzcd}[column sep=huge, row sep=large]
C^{\ast}(\Lambda) \arrow[r, "\widetilde{\sigma}"] \arrow[d, "\cong"'] & C^{\ast}(\Lambda) \otimes C^*(G) \arrow[d, "\cong"] \\
\mathcal{O}_{X(\Lambda)} \arrow[r, "\gamma"] & \mathcal{O}_{X(\Lambda)} \otimes C^*(G)
\end{tikzcd}
\]
\end{rem}
Next we will show that the crossed product of the product system $X(\Lambda)$ by the coaction $\sigma = (\sigma_n)$ is again a product system of a $k$-graph, namely of the skew-product $k$-graph $\Lambda \times_c G$.
\begin{lemma}\label{lem_skewgraph_product_system}
   Let $(\Lambda, d)$ be row-finite higher rank $k$-graph without any sources, and $c:\Lambda\to G$ be a labelling of $\Lambda$ by discrete group $G$. Consider the product system $X(\Lambda\times_c G)$ induced from the skew product graph $\Lambda\times_c G$. Let $\sigma$ be the coaction of $G$ on $X(\Lambda)$ as described in the \autoref{rem_higher_rank_coactions}, and consider the product system $X(\Lambda)\rtimes_\sigma G$. Then, 
   \[
    X(\Lambda\times_c G) \cong X(\Lambda)\rtimes_\sigma G.
   \]
\end{lemma}
\begin{proof}
For $\tau\in \Lambda$ and $n\in \N^k$, we have
\begin{align*}
    j_{X_n}(\chi_\tau) &= (\mathrm{id}\otimes \lambda)(\sigma_n (\chi_\tau)) = (\mathrm{id}\otimes \lambda)(\chi_\tau \otimes u_{c(\tau)} ) = \chi_\tau \otimes \lambda_{c(\tau)}.
\end{align*}
For $t\in G$, we have $j_{G}(\chi_t) = 1\otimes e_{t,t}$, where $e_{t,t}$ is the matrix unit given by $e_{t,t}(\xi)=\langle e_{t},\xi \rangle e_t$. And hence, $j_{X_n}(\chi_\tau)j_G(\chi_{t})=\chi_\tau \otimes e_{c(\tau)t,t}$. 

For $n\in \mathbb{N}^k$, define $\Omega_n: X_n(\Lambda \times_c G) \to X_n(\Lambda) \rtimes_{\sigma_n} G$ by
  \[
  \Omega_n(\chi_{(\tau, t)})=j_{X_n}(\chi_\tau)j_G(\chi_{t})=\chi_\tau \otimes e_{c(\tau)t,t}.
  \]
It is easy to verify that $\Omega_n$ is isomorphism of $C^{\ast}$-correspondences. Next we will show $\Omega_n$ is multiplicative, take $\tau\in \Lambda^m$ and $\nu\in \Lambda^n$ and $s,t\in G$. Then, 
\begin{align*}
   \Omega_{m}(\chi_{(\tau,s)}).\Omega_{n}(\chi_{(\nu,t)})&= (\chi_\tau \otimes e_{c(\tau)s,s})(\chi_\nu \otimes e_{c(\nu)t,t}) \\
   &= \chi_\tau \chi_\nu \otimes e_{c(\tau)s,s} e_{c(\nu)t,t}.
\end{align*}
Now, $\chi_\tau \chi_\nu\neq 0$ only if $s(\tau)=r(\nu)$ and $e_{c(\tau)s,s} e_{c(\nu)t,t}\neq 0$ only if $s=c(\nu)t$. Thus, 
\begin{align*}
   \Omega_{m}(\chi_{(\tau,s)}).\Omega_{n}(\chi_{(\nu,t)})
   &= \chi_{\tau\nu} \otimes e_{c(\tau)c(\nu)t,t}
\end{align*}
On the other hand $\chi_{(\tau, s)}\chi_{(\nu,t)}$ is nonzero only if $s(\tau)=r(\nu)$ and $s=c(\nu)t$. Thus,
\begin{equation*}
\begin{split}
    \Omega_{m+n}(\chi_{(\tau, s)}\chi_{(\nu,t)}) &= \Omega_{m+n}(\chi_{(\tau\nu,t)}) = \chi_{\tau\nu} \otimes e_{c(\tau\nu)t,t} = \chi_{\tau\nu} \otimes e_{c(\tau)c(\nu)t,t}.  
\end{split}
\end{equation*}
Hence, we have $\Omega_{m}(\chi_{(\tau,s)}).\Omega_{n}(\chi_{(\nu,t)})=\Omega_{m+n}(\chi_{(\tau, s)}\chi_{(\nu,t)})$. Therefore, we conclude that the family of maps $\{\Omega_n\}_{n\in \N^k}$ satisfy the multiplication of the product systems $X(\Lambda\times_c G)$ and $X(\Lambda)\rtimes_\sigma G$. Therefore, we have an isomorphism between the product systems $X(\Lambda\times_c G)$ and $X(\Lambda)\rtimes_\sigma G$.
\end{proof}
Combining \autoref{lem_skewgraph_product_system} with \autoref{thm_hao_ng_ps} yields the main result of this section.
\begin{theorem}\label{thm_skew_product}
  Let $\Lambda$ be a row-finite $k$-graph without sources, let $c$ be a labelling of $\Lambda$ by a discrete group $G$, and let $\widetilde{\sigma}$ be the coaction of $G$ on $C^{\ast}(\Lambda)$ given by
  \[
    \widetilde{\sigma}(s_{\omega})=s_{\omega}\otimes u_{c(\omega)}    \quad\text{and}\quad    \widetilde{\sigma}(p_{v})=p_v\otimes 1    \qquad(\omega\in\Lambda,\ v\in\Lambda^0).
  \]
  Then $C^\ast(\Lambda\times_c G)\cong C^{\ast}(\Lambda)\rtimes_{\widetilde{\sigma}} G$.
\end{theorem}

\begin{proof}
  The skew product $\Lambda\times_c G$ is again a row-finite $k$-graph without sources, so by \cite[Example 2.2]{deaconu_huang} we have
  \[
    C^*(\Lambda\times_c G)\cong\mathcal O_{X(\Lambda\times_c G)}    \quad\text{via}\quad s_{(\omega,t)}\mapsto k_{X(\Lambda\times_c G)}(\chi_{(\omega,t)}).
  \]
  By \autoref{lem_skewgraph_product_system}, $X(\Lambda\times_c G)\cong X(\Lambda)\rtimes_\sigma G$ as product systems, and an isomorphism of product  systems induces an isomorphism of their Cuntz--Pimsner algebras. Hence $\mathcal O_{X(\Lambda\times_c G)}\cong\mathcal O_{X(\Lambda)\rtimes_\sigma G}$.

  Next we check the hypothesis of \autoref{thm_hao_ng_ps}. The coaction $\sigma_0$ of $G$ on $A=C_0(\Lambda^0)$ is trivial, that is, $\sigma_0(a)=a\otimes 1$. Hence, for every ideal $I$ of $A$, every $a\in I$, $b\in A$ and $f\in C^*(G)$,
  \[
    \sigma_0(a)(b\otimes f)=ab\otimes f\in I\otimes C^*(G)    \quad\text{and}\quad    (b\otimes f)\sigma_0(a)=ba\otimes f\in I\otimes C^*(G).
  \]
  In particular, $\sigma_0(I_{X_n(\Lambda)})\subset M(A\otimes C^*(G);I_{X_n(\Lambda)}\otimes C^*(G))$ for all $n\in\mathbb{N}^k$. Thus \autoref{thm_hao_ng_ps} gives
  \[
    \mathcal O_{X(\Lambda)\rtimes_\sigma G}\cong\mathcal O_{X(\Lambda)}\rtimes_\gamma G,
  \]
  where $\gamma$ is the coaction of \autoref{thm_coaction_X}.

  Finally, let $h\colon\mathcal O_{X(\Lambda)}\to C^*(\Lambda)$ be the canonical isomorphism, with $h(k_n(\chi_\omega))=s_\omega$ and $h(k_0(\chi_v))=p_v$. Since, $\gamma\circ k_n=\overline{k_n\otimes\mathrm{id}}\circ\sigma_n$,
  \[
    (h\otimes\mathrm{id})\gamma(k_n(\chi_\omega)) =(h\otimes\mathrm{id})\big(k_n(\chi_\omega)\otimes u_{c(\omega)}\big) =s_\omega\otimes u_{c(\omega)}    =\widetilde\sigma\big(h(k_n(\chi_\omega))\big),
  \]
  and similarly for $k_0(\chi_v)$. These elements generate $\mathcal O_{X(\Lambda)}$, so $h$ is $\gamma$--$\widetilde\sigma$ equivariant, and $h\rtimes G$ is an isomorphism $\mathcal O_{X(\Lambda)}\rtimes_\gamma G\cong C^*(\Lambda)\rtimes_{\widetilde\sigma}G$. Combining these isomorphisms,
  \[
    C^*(\Lambda\times_c G)\cong\mathcal O_{X(\Lambda\times_c G)}   \cong\mathcal O_{X(\Lambda)\rtimes_\sigma G}   \cong\mathcal O_{X(\Lambda)}\rtimes_\gamma G   \cong C^*(\Lambda)\rtimes_{\widetilde\sigma}G. \qedhere
  \]
\end{proof}
\textbf{Acknowledgements:} The authors are very grateful to S. Sundar for suggesting the problem and for many fruitful discussions. The first author acknowledges the support of the Institute of Mathematical Sciences, Chennai, India.

\printbibliography

@article{KALISZEWSKI20131,
title = {Functoriality of Cuntz–Pimsner correspondence maps},
journal = {Journal of Mathematical Analysis and Applications},
volume = {405},
number = {1},
pages = {1-11},
year = {2013},
issn = {0022-247X},
doi = {https://doi.org/10.1016/j.jmaa.2013.02.069},
url = {https://www.sciencedirect.com/science/article/pii/S0022247X13001923},
author = {S. Kaliszewski and John Quigg and David Robertson}
}

@article {Arveson,
    AUTHOR = {Arveson, William},
     TITLE = {Continuous analogues of {F}ock space},
   JOURNAL = {Mem. Amer. Math. Soc.},
  FJOURNAL = {Memoirs of the American Mathematical Society},
    VOLUME = {80},
      YEAR = {1989},
    NUMBER = {409},
     PAGES = {iv+66},
      ISSN = {0065-9266,1947-6221},
   MRCLASS = {47D25 (46L55 46M20 47C10 47D05)},
  MRNUMBER = {987590},
MRREVIEWER = {Palle\ E. T. Jorgensen},
       DOI = {10.1090/memo/0409},
       URL = {https://doi.org/10.1090/memo/0409},
}

@article {fowler_raeburn_prodsys,
    AUTHOR = {Fowler, Neal J. and Raeburn, Iain},
     TITLE = {Discrete product systems and twisted crossed products by
              semigroups},
   JOURNAL = {J. Funct. Anal.},
  FJOURNAL = {Journal of Functional Analysis},
    VOLUME = {155},
      YEAR = {1998},
    NUMBER = {1},
     PAGES = {171--204},
      ISSN = {0022-1236,1096-0783},
   MRCLASS = {46L55},
  MRNUMBER = {1623138},
MRREVIEWER = {Claire\ Anantharaman-Delaroche},
       DOI = {10.1006/jfan.1997.3227},
       URL = {https://doi.org/10.1006/jfan.1997.3227},
}

@article {Fowler_Prodsys_compact,
    AUTHOR = {Fowler, Neal J.},
     TITLE = {Compactly-aligned discrete product systems, and generalization
              of {$\mathcal{O}_\infty$}},
   JOURNAL = {Internat. J. Math.},
  FJOURNAL = {International Journal of Mathematics},
    VOLUME = {10},
      YEAR = {1999},
    NUMBER = {6},
     PAGES = {721--738},
      ISSN = {0129-167X,1793-6519},
   MRCLASS = {46L05},
  MRNUMBER = {1715181},
       DOI = {10.1142/S0129167X99000306},
       URL = {https://doi.org/10.1142/S0129167X99000306},
}

@article {Dinh_Prodsystem,
    AUTHOR = {Dinh, Hung T.},
     TITLE = {Discrete product systems and their {$C^{\ast}$}-algebras},
   JOURNAL = {J. Funct. Anal.},
  FJOURNAL = {Journal of Functional Analysis},
    VOLUME = {102},
      YEAR = {1991},
    NUMBER = {1},
     PAGES = {1--34},
      ISSN = {0022-1236,1096-0783},
   MRCLASS = {46L05 (46L35)},
  MRNUMBER = {1138835},
MRREVIEWER = {G.\ A.\ Elliott},
       DOI = {10.1016/0022-1236(91)90133-P},
       URL = {https://doi.org/10.1016/0022-1236(91)90133-P},
}

@article {DKQ_Group_action_topological_graph,
    AUTHOR = {Deaconu, Valentin and Kumjian, Alex and Quigg, John},
     TITLE = {Group actions on topological graphs},
   JOURNAL = {Ergodic Theory Dynam. Systems},
  FJOURNAL = {Ergodic Theory and Dynamical Systems},
    VOLUME = {32},
      YEAR = {2012},
    NUMBER = {5},
     PAGES = {1527--1566},
      ISSN = {0143-3857,1469-4417},
   MRCLASS = {37A55 (05C90 22D40 46L55)},
  MRNUMBER = {2974209},
MRREVIEWER = {Claire\ Anantharaman-Delaroche},
       DOI = {10.1017/S014338571100040X},
       URL = {https://doi.org/10.1017/S014338571100040X},
}

@article {kumjian_higher_rank_graph,
    AUTHOR = {Kumjian, Alex and Pask, David},
     TITLE = {Higher rank graph {$C^\ast$}-algebras},
   JOURNAL = {New York J. Math.},
  FJOURNAL = {New York Journal of Mathematics},
    VOLUME = {6},
      YEAR = {2000},
     PAGES = {1--20},
      ISSN = {1076-9803},
   MRCLASS = {46L35 (46L45)},
  MRNUMBER = {1745529},
MRREVIEWER = {Michael\ Frank},
       URL = {http://nyjm.albany.edu:8000/j/2000/6_1.html},
}

@article{quigg_k-graphs,
title = {Coverings of k-graphs},
journal = {Journal of Algebra},
volume = {289},
number = {1},
pages = {161-191},
year = {2005},
issn = {0021-8693},
doi = {https://doi.org/10.1016/j.jalgebra.2005.01.051},
url = {https://www.sciencedirect.com/science/article/pii/S0021869305001286},
author = {David Pask and John Quigg and Iain Raeburn}
}

@article{quigg_skew_product,
    AUTHOR = {Kaliszewski, S. and Quigg, John and Raeburn, Iain},
     TITLE = {Skew products and crossed products by coactions},
   JOURNAL = {J. Operator Theory},
  FJOURNAL = {Journal of Operator Theory},
    VOLUME = {46},
      YEAR = {2001},
    NUMBER = {2},
     PAGES = {411--433},
      ISSN = {0379-4024,1841-7744},
   MRCLASS = {46L55},
  MRNUMBER = {1870415},
MRREVIEWER = {Aldo\ J.\ Lazar},
}

@article {book_categorical,
    AUTHOR = {Echterhoff, Siegfried and Kaliszewski, S. and Quigg, John and
              Raeburn, Iain},
     TITLE = {A categorical approach to imprimitivity theorems for
              {$C^*$}-dynamical systems},
   JOURNAL = {Mem. Amer. Math. Soc.},
  FJOURNAL = {Memoirs of the American Mathematical Society},
    VOLUME = {180},
      YEAR = {2006},
    NUMBER = {850},
     PAGES = {viii+169},
      ISSN = {0065-9266,1947-6221},
   MRCLASS = {46L55 (18A99 46L05 46L08 46M15)},
  MRNUMBER = {2203930},
MRREVIEWER = {Judith\ A.\ Packer},
       DOI = {10.1090/memo/0850},
       URL = {https://doi.org/10.1090/memo/0850},
}

@misc{kim_coactions,
      title={Coactions of Hopf $C^*$-algebras on Cuntz-Pimsner algebras}, 
      author={Dong-woon Kim},
      year={2015},
      eprint={1407.6106},
      archivePrefix={arXiv},
      primaryClass={math.OA},
      url={https://arxiv.org/abs/1407.6106}, 
}

@book{book_lance,
    AUTHOR = {Lance, E. C.},
     TITLE = {Hilbert {$C^*$}-modules},
    SERIES = {London Mathematical Society Lecture Note Series},
    VOLUME = {210},
      NOTE = {A toolkit for operator algebraists},
 PUBLISHER = {Cambridge University Press, Cambridge},
      YEAR = {1995},
     PAGES = {x+130},
      ISBN = {0-521-47910-X},
   MRCLASS = {46L05 (46H25 46K05 46L80 46M05 47D25)},
  MRNUMBER = {1325694},
MRREVIEWER = {Robert\ S.\ Doran},
       DOI = {10.1017/CBO9780511526206},
       URL = {https://doi.org/10.1017/CBO9780511526206},
}

@article{fowler_product_systems,
    AUTHOR = {Fowler, Neal J.},
     TITLE = {Discrete product systems of {H}ilbert bimodules},
   JOURNAL = {Pacific J. Math.},
  FJOURNAL = {Pacific Journal of Mathematics},
    VOLUME = {204},
      YEAR = {2002},
    NUMBER = {2},
     PAGES = {335--375},
      ISSN = {0030-8730,1945-5844},
   MRCLASS = {46L08},
  MRNUMBER = {1907896},
MRREVIEWER = {Arup\ Kumar\ Pal},
       DOI = {10.2140/pjm.2002.204.335},
       URL = {https://doi.org/10.2140/pjm.2002.204.335},
}

@article{hao_ng_iso,
title = {Crossed products of C*-correspondences by amenable group actions},
journal = {Journal of Mathematical Analysis and Applications},
volume = {345},
number = {2},
pages = {702-707},
year = {2008},
issn = {0022-247X},
doi = {https://doi.org/10.1016/j.jmaa.2008.04.058},
url = {https://www.sciencedirect.com/science/article/pii/S0022247X08004563},
author = {Gai Hao and Chi-Keung Ng}
}

@article{deaconu_huang,
    AUTHOR = {Deaconu, Valentin and Huang, Leonard},
     TITLE = {Group actions on product systems},
   JOURNAL = {New Zealand J. Math.},
  FJOURNAL = {New Zealand Journal of Mathematics},
    VOLUME = {54},
      YEAR = {2023},
     PAGES = {33--47},
      ISSN = {1171-6096,1179-4984},
   MRCLASS = {46L05 (46L55)},
  MRNUMBER = {4661865},
       DOI = {10.53733/311},
       URL = {https://doi.org/10.53733/311},
}

@article{coaction_quigg,
 ISSN = {00255521, 19031807},
 URL = {http://www.jstor.org/stable/43905417},
 author = {S. KALISZEWSKI and J. QUIGG and D. ROBERTSON},
 journal = {Mathematica Scandinavica},
 number = {2},
 pages = {222--249},
 publisher = {Mathematica Scandinavica},
 title = {COACTIONS ON CUNTZ-PIMSNER ALGEBRAS},
 urldate = {2026-11-11},
 volume = {116},
 year = {2015}
}

@incollection{pimsner,
    AUTHOR = {Pimsner, Michael V.},
     TITLE = {A class of {$C^*$}-algebras generalizing both {C}untz-{K}rieger algebras and crossed products by {${\Z}$}},
 BOOKTITLE = {Free probability theory ({W}aterloo, {ON}, 1995)},
    SERIES = {Fields Inst. Commun.},
    VOLUME = {12},
     PAGES = {189--212},
 PUBLISHER = {Amer. Math. Soc., Providence, RI},
      YEAR = {1997},
      ISBN = {0-8218-0675-0},
   MRCLASS = {46L05 (46L55 46L80)},
  MRNUMBER = {1426840},
MRREVIEWER = {Michael\ Frank},
       DOI = {10.1090/fic/012/08},
       URL = {https://doi.org/10.1090/fic/012/08},
}

@article{katsura,
title = {On C*-algebras associated with C*-correspondences},
journal = {Journal of Functional Analysis},
volume = {217},
number = {2},
pages = {366-401},
year = {2004},
issn = {0022-1236},
doi = {https://doi.org/10.1016/j.jfa.2004.03.010},
url = {https://www.sciencedirect.com/science/article/pii/S002212360400093X},
author = {Takeshi Katsura}
}
\end{document}